\documentclass[11pt]{article}
\usepackage{amsmath,amssymb, amsfonts, amsthm}
\usepackage{tikz}
\usetikzlibrary{arrows.meta}
\usepackage[round]{natbib}
\usepackage{hyperref}
\usepackage{booktabs}
\usepackage[T1]{fontenc}
\usepackage{lmodern}

\usepackage[margin=1cm,left=2.5cm]{geometry}

\global\long\def\P{\mathbb{P}}%
\global\long\def\N{\mathbb{N}}%
\global\long\def\PP{\mathcal{P}}%
\global\long\def\E{\mathbb{E}}%
\global\long\def\R{\mathbb{R}}%
\global\long\def\G{\mathcal{G}}%
\global\long\def\F{\mathcal{F}}%
\global\long\def\S{\mathcal{S}}%
\global\long\def\B{\mathcal{B}}%
\global\long\def\L{\mathcal{L}}%
\global\long\def\charf{\mathbf{1}}%
\global\long\def\A{\mathcal{A}}%
\global\long\def\X{\mathcal{X}}%
\global\long\def\H{\mathcal{H}}%
\global\long\def\defined{\stackrel{\text{def }}{=}}%
\global\long\def\dw{\mathrm{d}}%
\global\long\def\cvar{\mathrm{CV@R}}%
\global\long\def\VaR{\mathrm{V@R}}%
\global\long\def\Zz{\mathcal{Z}}%
\global\long\def\esssup{\operatorname*{ess\,sup}}%
\global\long\def\essinf{\operatorname*{ess\,inf}}

\global\long\def\MCV{\mathrm{MCV}}%
\global\long\def\MVaR{\mathrm{MV@R}}%

\newtheorem{proposition}{Proposition}
\newtheorem{corollary}{Corollary}
\newtheorem{lemma}{Lemma}
\newtheorem{definition}{Definition}
\newtheorem{theorem}{Theorem}

\newtheorem{remark}{Remark}

\title{When Expectation Is Not Enough: Solution of Sequential Decision Problems with General Decision Criteria}
\author{Martin \v Sm\'\i d\thanks{Department of Decision-Making Theory,
Institute of Information Theory and Automation, Czech Academy of Sciences,
Pod Vod\'arenskou v\v e\v z\'\i\ 1143/4, 182~00 Prague~8, Czech Republic;
e-mail: \href{mailto:smid@utia.cas.cz}{smid@utia.cas.cz}.}}

\date{December 2026}

\begin{document}

\maketitle

\begin{abstract}
We thoroughly discuss the solution of sequential decision problems with a general decision criterion. We distinguish two kinds of dynamic programming equations (DPEs): the weak ones, in which the step minimizations take place on the spaces of policies, and the strong ones, i.e., the DPEs in the usual sense, in which the decisions depend only on the history. If the overall criterion can be decomposed into monotone conditional step criteria, solutions of the weak DPEs yield an optimal solution of the overall problem; the strong DPEs additionally require pointwise locality of the step criteria. Local decompositions exist for the expectation, the essential supremum and certainty equivalents, but monotone local decompositions generally do not exist for coherent risk measures. When the DPEs cannot be solved exactly, suitably measurable $\epsilon$-optimal solutions of the step problems constitute a $(T+1)\epsilon$-optimal solution of the overall problem, $T$ being the horizon, provided that the step criteria are pointwise local and translation invariant. Finally, we discuss how to solve problems with the mean--$\mathrm{CV@R}$ and mean--$\mathrm{V@R}$ criteria, which lack monotone local decompositions, by augmenting the action space or, for $\mathrm{V@R}$, by DPEs with the level as an additional state.
\end{abstract}

\section{Introduction}

Many real-life decision problems are sequential: decisions are made at several
time points and, in the course of the decision process, new information arrives
on which the subsequent decisions may depend. The aim of the decision maker is
to achieve the best possible overall result. When this situation is modelled
mathematically, the mainstream way is to regard the information as a stochastic
process or, more generally, as a filtration of the underlying probability space, and the result as a random variable, which is evaluated by means of a suitable
decision criterion.
In general, a continuum of decision times may be assumed
and/or the time horizon may be regarded as infinite. In the present paper,
however, we restrict ourselves to models with discrete decision times and
a finite horizon.

Sequential decision problems (SDPs) are studied in parallel within several fields, namely
(multistage) stochastic programming \citep{SDR}, the theory of Markov decision
processes \citep{Puterman1994}, (finite-horizon) dynamic programming
\citep{Bellman1957,Bertsekas2017} and, more recently, reinforcement learning
\citep{SuttonBarto2018,Powell2022}.

Both historically and at present, the expectation (mean) is the predominant decision criterion. One of the likely reasons for this is that
SDPs are usually solved by means of dynamic programming equations (DPEs) relying on a time decomposition of the decision criterion, which is easy for expectation-based criteria but difficult or impossible for most other ones. This applies also to solution techniques which, like stochastic dual dynamic programming (SDDP) \citep{PereiraPinto1991}, do not use DPEs directly but still utilize time decompositions of the SDP.

For practical purposes, however, the expectation is not always suitable, mainly because it does not reflect risk aversion. The classical way of taking risk aversion into account is the expected utility \citep{Bernoulli1738,vNM1947}, which, for losses, can be expressed by means of the certainty equivalent $\mathrm{CE}_v$ of an increasing convex disutility $v$; another one is the mean--variance criterion of \cite{Markowitz1952}. In banking, the Value at Risk ($\VaR$), i.e., a quantile of the loss, became the first widely adopted measure for determining the capital to be held against possible losses \citep{BCBS1996}, although it ignores how large the losses beyond it are and may penalize diversification. To characterize ``reasonable'' risk measures, \cite{ArtznerEtAl1999} defined \emph{coherent} risk measures as those which are monotone, translation invariant, positively homogeneous and subadditive. The expectation and the essential supremum are coherent, the former, however, ignoring risk and the latter being prohibitively conservative, while the mean--variance criterion, $\mathrm{CE}_v$ (unless $v$ is affine) and $\VaR$ are not coherent. One of the most popular coherent risk measures is the Conditional Value at Risk ($\cvar$), the mean of the upper tail of the loss distribution, which can be incorporated into convex stochastic programs while preserving their convexity \citep{RockafellarUryasev2002}. As $\VaR$ and $\cvar$ ignore a large part of the distribution, they are not suitable overall decision criteria on their own; instead, their weighted averages with the expectation can be used, namely the mean--$\VaR$ ($\MVaR$), which is not coherent, and the mean--$\cvar$ ($\MCV$), which is. No coherent risk measure, however, diversifies between a sure and a random loss,\footnote{By translation invariance and positive homogeneity, $\rho(\lambda Y+(1-\lambda)c)=\lambda\rho(Y)+(1-\lambda)c$ for any coherent $\rho$, random loss $Y$, sure loss $c\in\R$ and $0\leq\lambda\leq 1$. Being linear in $\lambda$, this is minimized at $\lambda=0$ or $\lambda=1$, so no mixture of the sure and the random position is strictly preferred to both of them.} which makes coherent risk measures rather unrealistic decision criteria. This is possible for \emph{convex} risk measures \citep{FollmerSchied2002}, in which positive homogeneity and subadditivity are replaced by convexity, e.g., for the entropic risk measure, which can also be interpreted as a certainty equivalent of the expected  exponential disutility.

Criteria other than the expectation appear in SDPs more and more frequently. Of the works on general criteria, we mention, e.g., \cite{Ruszczynski2010}, formulating DPEs for decision criteria formed by a composition of coherent risk mappings, \cite{ShapiroUgurlu2016,Shapiro2017,ShapiroTutorial2021}, dealing with the decomposition of general criteria and the equivalence of the solutions of the DPEs and those of the overall problem, \cite{PflugPichler2016}, constructing (non-local) decompositions of coherent risk measures, and \cite{Hau2023}, formulating DPEs for $\VaR$ as the overall criterion.

We generalize several of these results. After introducing the setting in Section~\ref{sec:setting}, we discuss, in Section~\ref{sec:decomp}, decompositions of overall decision criteria into (conditional) step criteria and study properties of the latter. 
Special attention is paid to local decompositions, which are suitable for DPEs. Roughly speaking, a step criterion is local if, at any point of time, its value depends only on what has happened or can happen in the future and not on what has not happened or could happen given different past events. Local decompositions exist for the expectation and the essential supremum, formed by their conditional counterparts, and, consequently, for $\E$-based criteria, such as $\mathrm{CE}_v$, whereas monotone local decompositions generally do not exist for coherent risk measures (Appendix~\ref{sec:ce}). We also show that strictly monotone local decompositions are unique provided that the step criteria map conditional constants into themselves.

Section~\ref{sec:dpe} is devoted to DPEs. We first formulate their weak form, in which the step minimizations take place on the spaces of policies, and show that, under very general conditions, namely monotonicity of the step criteria, its solutions yield an optimal solution of the overall problem. The DPEs in the usual (strong) sense, in which the decisions depend only on the history, i.e., on the past controls and the events that have occurred, require, in addition, pointwise locality of the step criteria. Finally, we deal with the situation when no solution of the DPEs is known: we show that the weak DPEs still hold if the step criteria are local and upper continuous and the losses are bounded from below, and that, for pointwise local and translation invariant step criteria, suitably measurable $\epsilon$-optimal solutions of the step problems constitute a $(T+1)\epsilon$-optimal solution of the overall problem, $T$ being the time horizon.

Finally, Section~\ref{sec:nonlocal} is devoted to $\MCV$ and $\MVaR$, which generally have no monotone local decompositions: we discuss their non-local decompositions and possible ways of solving the corresponding problems, which, for $\MCV$, means an augmentation of the action space, while, for $\VaR$, both DPEs with the level as an additional state and augmentation (applicable also to $\MVaR$) are possible.

\section{Setting}
\label{sec:setting}

Let $(\Omega,\F,\P)$ be a probability space such that $(\Omega,\F)$ is a Borel space, i.e., it is Borel isomorphic to a Borel subset of $[0,1]$ (e.g., $(\R^n,\B(\R^n))$)\footnote{That is, there exist a Borel set $E\subseteq[0,1]$ and a bijection $\varphi:\Omega\to E$ such that both $\varphi$ and $\varphi^{-1}$ are measurable, $E$ being equipped with the trace $\sigma$-algebra $\B(E)=\{B\cap E: B\in\B([0,1])\}$; then, $\F=\{\varphi^{-1}(B): B\in\B(E)\}$. In particular, $\F$ is countably generated, e.g., by the sets $\varphi^{-1}([0,q])$, $q\in\mathbb Q\cap[0,1]$. Every complete separable metric space, equipped with its Borel $\sigma$-algebra, is a Borel space \citep[Theorem~A1.2]{Kallenberg02}.}, and let
$
\{\emptyset,\Omega\}=\F_0\subseteq \F_1\subseteq \cdots
\subseteq \F_T\subseteq \F
$
be a filtration of countably generated $\sigma$-algebras, i.e., $\F_t=\sigma(A_{t,1},A_{t,2},\dots)$ for some events $A_{t,1},A_{t,2},\dots$, $1\leq t\leq T$ (e.g., $\F$ itself, which is countably generated as $(\Omega,\F)$ is a Borel space\footnote{Rather surprisingly, sub-$\sigma$-algebras of $\F$ need not be countably generated, see \cite[Example~2.53]{Doberkat14}.}; $\sigma(X)$ for a random vector $X$ with values in $\R^d$, or any $\sigma$-algebra if $\Omega$ is countable). Let $\A$ be a metric (control) space equipped with its Borel $\sigma$-algebra $\B(\A)$ (e.g., $(\R^k,\B(\R^k))$). 
Let
\[
y:\A^{T+1}\times\Omega\to\mathbb R
\]
be a jointly measurable loss function depending on the controls taken at times $0,\dots,T$ and on chance. 
Here and in what follows, whenever $\A^k$ is involved in joint measurability, we consider the $\sigma$-algebra $\B(\A)^{\otimes k}$.
Let
\[
\Pi
=
\left\{
\pi=(\pi_0,\ldots,\pi_T):
\pi_t:\Omega\to\A,\ 
\pi_t \triangleleft \F_t,
g_t(\bar\pi_t,S_t)\geq 0,\ 0\leq t\leq T
\right\}
\]
be the set of admissible policies, where, for each $0 \leq t \leq T$, $g_t:\A^{t+1} \times \S \rightarrow \R$ is a jointly measurable function and $S_t: \Omega \rightarrow \S$, $S_t \triangleleft \F_t$, is a random element 
taking values in a metric space $\S$ equipped with its Borel $\sigma$-algebra $\B(\S)$; here and in what follows, $\pi \triangleleft \G$ means that $\pi$ is $\G$-measurable, and $\bar x_t \defined (x_0,\dots,x_t)$ for any vector $x = (x_0,\dots,x_T)$.

\begin{remark}
The description of information flow by means of a filtration is typical of the stochastic programming (SP) literature, while, in the dynamic programming (DP) and Markov decision process (MDP) literature, a simpler setting is assumed:
\begin{equation}
\S = \R^m,\qquad \F_t = \sigma(S_1,\dots,S_t),\quad 1 \leq t \leq T.
\label{eq:smeas}
\end{equation}
Moreover, (\ref{eq:smeas}) often arises naturally in SP applications (if there are random elements that do not influence constraints, they can be added to $S_\bullet$ as additional coordinates without loss of generality). Note that each $\F_t$ is then countably generated because $\S$ is Borel.

Assumption (\ref{eq:smeas}) simplifies things, as the  (rather abstract) requirement $\pi_t \triangleleft \F_t$ becomes, by \cite[Lemma~1.13]{Kallenberg02}, equivalent to the existence of a measurable mapping $p_t:\S^t \rightarrow \A$ such that $\pi_t = p_t(S_1,\dots,S_t)$, provided that $\A$ is a Borel space. 

For consistency with the SP literature, however, we keep the more general setting.

\end{remark}

Further, for any $\pi\in\Pi$, put
\[
Y_\pi(\omega)\defined
y(\pi_0, \pi_1(\omega),\ldots,\pi_T(\omega),\omega),
\]
i.e., the loss given that policy $\pi$ has been applied. Fix $0 \leq p \leq \infty$ and assume that $Y_\pi \in L^p(\F)\defined L^p(\Omega,\F,\P)$ for each $\pi \in \Pi$. Recall that, for a $\sigma$-algebra $\G\subseteq\F$, the elements of $L^p(\G)$ are a.s.\ equivalence classes.  When dealing with individual random variables, we also write $Y\in L^p(\G)$ for a $\G$-measurable random variable $Y$ whose class belongs to $L^p(\G)$ and, for a mapping $\varrho$ defined on $L^p(\G)$, we write $\varrho(Y)$ for $\varrho$ applied to the class of $Y$.

Finally, let
\[
\rho: L^p(\F) \rightarrow \R
\]
be a criterion functional.

\section{Decomposition of $\rho$}
\label{sec:decomp}

\begin{definition} A collection 
\begin{equation}
\varrho_t: L^p(\F_{t+1}) \rightarrow L^p(\F_t),\qquad 0\leq t \leq T,
\label{eq:vrs}
\end{equation}
with $\F_{T+1} \defined \F$, 
is called a \emph{decomposition of $\rho$ according to $(\F_t)_{t=0}^T$} if
\begin{equation}
\rho(Z) = \varrho_0(\varrho_1(\dots \varrho_T(Z)  \dots )),\qquad Z \in L^p(\F),
\label{eq:dec}
\end{equation}
where we identify $L^p(\F_0)$ with $\R$, $\F_0$ being trivial.
\end{definition}

\begin{remark} Such a decomposition, albeit not very practical, always exists: for instance, put $\varrho_T(Z) \defined \rho(Z)$ (a constant) and, for $t<T$, let $\varrho_t$ be any mapping with $\varrho_t(c)=c$ for constants $c$, e.g., $\varrho_t(X)=\E(X|\F_t)$ if $p\geq 1$.
\end{remark}

Decomposition (\ref{eq:dec}) naturally gives rise to the collection 
\[
\rho_t:L^p(\F)\rightarrow L^p(\F_{t}), \qquad
\rho_t(\bullet) \defined \varrho_t(\varrho_{t+1}(\dots \varrho_T(\bullet) \dots)), \qquad 0\leq t \leq T;
\]
for any $Y$, $\rho_t(Y)$ can be understood as an evaluation of the (random) loss $Y$ from the perspective of time $t$.

\subsection{Monotone Decompositions}

\begin{definition} Let $\H \subseteq \G \subseteq \F$ be $\sigma$-algebras.
We say that a mapping $\varrho:L^p(\G)\rightarrow L^p(\H)$ is 
\begin{description}
\item[(M)] \emph{monotone} if $Y \leq Z \text{ a.s.} \Rightarrow \varrho(Y) \leq \varrho(Z) \text{ a.s.}$ for each $Y,Z \in L^p(\G)$. 
\item[(M$^\star$)] \emph{strictly monotone} if it is monotone and, for any $A \in \G$ with $\P[A] >0$ and any $Y,Z \in L^p(\G)$,
\[
Y\geq Z \text{ a.s.\ with } Y > Z\text{ on $A$}\Rightarrow \varrho(Y) > \varrho(Z) \text{ with positive probability}.
\]
\end{description}
\end{definition}

Applying (M) to $Y\leq Z$ and to $Z\leq Y$, we get:

\begin{lemma} \label{lem:aseq} For any monotone mapping $\varrho:L^p(\G)\rightarrow L^p(\H)$ 
$$
Y = Z \text{ a.s.} \Rightarrow \varrho(Y) = \varrho(Z) \text{ a.s.}
$$
for each $Y,Z \in L^p(\G)$.
\end{lemma}

There is a relation between the monotonicity of $(\varrho_t)$ and time consistency of $(\rho_t)$, widely studied in the literature (see, e.g., \cite{Ruszczynski2010}).

\begin{definition}
We say that the collection $(\rho_t: L^p(\F)\rightarrow L^p(\F_{t}))_{t=0}^T$ is \emph{time consistent} if
\begin{description}
\item[(C)] $\rho_t(X)\geq\rho_t(Y) \text{ a.s.}\Rightarrow\rho_s(X)\geq\rho_s(Y) \text{ a.s.}$ for each $0 \leq s < t\leq T$ and $X,Y \in L^p(\F)$.
\end{description}
\end{definition}

\begin{proposition} \label{prop:tc}
(i) If $\varrho_0,\dots,\varrho_T$ is a decomposition of $\rho$ according to $(\F_t)$ 
such that $\varrho_t$ is monotone on $\mathrm{Im}(\rho_{t+1})$, i.e., (M) holds for $Y,Z\in\mathrm{Im}(\rho_{t+1})$, for each $0\leq t<T$ (in particular, if $\varrho_0,\dots,\varrho_{T-1}$ are monotone), then $(\rho_t)_{t=0}^T$ is time consistent. \\
(ii) Let $(\rho_t: L^p(\F)\rightarrow L^p(\F_t), 0\leq t\leq T)$ be time consistent with $\rho_0=\rho$ and put $\rho_{T+1}(Y)\defined Y$. Then there exists a decomposition $\varrho_0,\dots,\varrho_T$ of $\rho$ according to $(\F_t)$ such that $\rho_t=\varrho_t\circ\dots\circ\varrho_T$, $0\leq t\leq T$, and $\varrho_t$ is monotone on $\mathrm{Im}(\rho_{t+1})$ for each $0\leq t<T$.
\end{proposition}

\begin{proof} 
(i) follows from the fact that $\rho_s=\varrho_s\circ\dots\circ\varrho_{t-1}\circ\rho_t$, $s<t$, as $\varrho_u$ maps $\mathrm{Im}(\rho_{u+1})$ into $\mathrm{Im}(\rho_u)$.

\noindent Ad (ii). Let $0 \leq \tau \leq T$ and put
\[
\varrho_\tau(X)\defined
\begin{cases}
\rho_\tau(Y)\text{ for some }Y\in M_X, & X \in \mathrm{Im}(\rho_{\tau+1}),\\
0, & \text{otherwise},
\end{cases}
\qquad  X \in L^p(\F_{\tau+1}),
\]
where, for any $X \in L^p(\F_{\tau+1})$,
\[
M_X \defined \{Y \in L^p(\F):\rho_{\tau+1}(Y)=X\text{ a.s.}\}.
\]
The definition does not depend on the choice of $Y\in M_X$: 
trivially for $\tau=T$, and, for $0\leq \tau <T$, if $Y,Z \in M_X$, then, by the definition of $M_X$, $\rho_{\tau+1}(Y)=\rho_{\tau+1}(Z)\,(=X)$ a.s., implying, by (C) applied twice (the second time with $Y$ and $Z$ interchanged) with $s=\tau$ and $t=\tau+1$, that $\rho_\tau(Y)=\rho_\tau(Z)\,(=\varrho_\tau(X))$.

Now, for any $Y \in L^p(\F)$, trivially $Y \in M_{\rho_{\tau+1}(Y)}$, so
\[
\varrho_\tau(\rho_{\tau+1}(Y))=\rho_{\tau}(Y)\quad\text{a.s.}
\]
Applying this recursively for $\tau=T,T-1,\dots,0$, we get $\rho_\tau=\varrho_\tau\circ\dots\circ\varrho_T$ and, as $\rho_0=\rho$, $(\varrho_t)$ is a decomposition of $\rho$.

Finally, let $0\leq t<T$ and $R,S \in \mathrm{Im}(\rho_{t+1})$ with $R \geq S$ a.s., and choose $Y,Z \in L^p(\F)$ with $\rho_{t+1}(Y)=R$ and $\rho_{t+1}(Z)=S$ a.s. By (C) with $s=t$ and $t+1$ in place of $t$, $\varrho_t(R)=\rho_t(Y)\geq\rho_t(Z)=\varrho_t(S)$ a.s.

\end{proof}

\subsection{Local Conditional Criteria}

Later in this paper, a special role will be played by decompositions formed by local step criteria.

\begin{definition} A mapping $\varrho:L^p(\G) \rightarrow L^p(\H)$, $\H \subseteq \G \subseteq \F$, is
\begin{description}
\item[(L)] \emph{local} if, for each $A \in \H$ and each $Y,Z \in L^p(\G)$, the following implication holds: $Y = Z \text{ on $A$} \Rightarrow \varrho(Y) = \varrho(Z)$ on $A$.
\end{description}
\end{definition}
Our notion of locality~(L) is equivalent to the \emph{local property} of \cite[Proposition~3.3]{CheriditoDelbaenKupper2006}, i.e., $\varrho(\charf_A Y+\charf_{A^c}Z)=\charf_A\varrho(Y)+\charf_{A^c}\varrho(Z)$ for each $A\in\H$ and $Y,Z\in L^p(\G)$;\footnote{If $\varrho$ is local, then $W\defined\charf_A Y+\charf_{A^c}Z$ coincides with $Y$ on $A$ and with $Z$ on $A^c\in\H$, which gives the identity. Conversely, if $Y=Z$ on $A$, then $Z=\charf_A Y+\charf_{A^c}Z$, so the identity gives $\varrho(Z)=\varrho(Y)$ on $A$.} there, however, it is not assumed but derived from monotonicity and $\F_\tau$-translation invariance of mappings on bounded processes. This definition of locality differs from that of \cite[Definition~4]{Ruszczynski2010}, which is stronger. Later in this paper, a stronger version of (L), pointwise locality (L$^\star$), will be introduced.

Under additional assumptions, monotone local decompositions are unique.

\begin{definition} A mapping $\varrho:L^p(\G) \rightarrow L^p(\H)$, $\H \subseteq \G \subseteq \F$, is
\begin{description}
\item[(N)] \emph{normalized} if $\varrho(X)=X$ for each $X\in L^p(\H)$.
\end{description}
\end{definition}

\begin{proposition}\label{prop:uniq}
Let $(\varrho_t)$ and $(\tilde\varrho_t)$ be two decompositions of $\rho$ consisting of local,
monotone and normalized conditional criteria, and let $(\tilde\varrho_t)$ be, in addition, strictly
monotone. Then $\tilde\varrho_t=\varrho_t$ for each $0\leq t\leq T$.
\end{proposition}

\begin{proof}
Put $\rho_{T+1}(Y)=\tilde\rho_{T+1}(Y)\defined Y$. By (N), for $X\in L^p(\F_{t+1})$,
$\varrho_t(X)=\varrho_t(\rho_{t+1}(X))=\rho_t(X)$ and, similarly, $\tilde\varrho_t(X)=\tilde\rho_t(X)$,
so it suffices to show that $\rho_t=\tilde\rho_t$.

For $t=0$, $\rho_0=\rho=\tilde\rho_0$ trivially.

Fix $1 \leq t \leq T$  and note that $\rho_t$ and $\tilde\rho_t$ are local as they are compositions of local mappings, and
that $\varphi\defined\varrho_0\circ\dots\circ\varrho_{t-1}$ is monotone and
$\psi\defined\tilde\varrho_0\circ\dots\circ\tilde\varrho_{t-1}$ strictly monotone, with 
$\varphi
\circ
\rho_t=
\psi
\circ
\tilde
\rho_t=
\rho$. 
Let $Y\in L^p(\F)$, put $X\defined\rho_t(Y)$ and 
assume that
$C\defined\{\tilde\rho_t(Y)>X\}\in\F_t$ has positive probability. Put $W\defined\charf_C Y+\charf_{C^c}X$.
By locality and (N), 
$$\rho_t(W)=\charf_C \rho_t(Y)+\charf_{C^c}\rho_t(X) 
=\charf_C X +\charf_{C^c}X =
 X=\rho_t(X)$$ a.s., while 
$$\tilde\rho_t(W)=\charf_C \tilde\rho_t(Y)+\charf_{C^c}\tilde\rho_t(X)= \charf_C \tilde\rho_t(Y)+\charf_{C^c}X \geq X=\tilde\rho_t(X)$$ a.s.
with strict inequality on $C$. Consequently, $\rho(W)=\varphi(\rho_t(W))=\varphi(\rho_t(X))=\rho(X)$
a.s. by Lemma \ref{lem:aseq}, whereas $\rho(W)=\psi(\tilde\rho_t(W))>\psi(\tilde\rho_t(X))=\rho(X)$
with positive probability (hence w.p. $1$), a contradiction. The case $\P[\tilde\rho_t(Y)<X]>0$ is symmetric.
\end{proof}

\subsection{Pointwise Local Conditional Criteria}

As elements of $L^p$ are determined only up to null sets, (L) says nothing about events of probability zero. The strong DPEs of Section~\ref{sec:dpe}, however, evaluate the step criteria on the atoms of the filtration, which may be of zero probability; they therefore require a pointwise form of locality. To define it, we first recall the notion of atoms.

Following \cite[Section~6.2]{Hoffmann94}, the \emph{atoms} of a $\sigma$-algebra $\G$ are the equivalence classes of the relation $\omega'\equiv\omega$ iff $\charf_G(\omega')=\charf_G(\omega)$ for each $G\in\G$; we denote by 
$\mu_\G(\omega) \defined \{\omega' \in \Omega:\charf_{G}(\omega)=\charf_{G}(\omega') \forall G\in \G \}$ the atom containing $\omega$ and by $\aleph(\G)$ the set of atoms of $\G$. Clearly, the atoms form a partition of $\Omega$, and each $G\in\G$ is a union of atoms of $\G$. However, atoms generally need not belong to $\G$.\footnote{Atoms of a $\sigma$-algebra should not be confused with atoms of probability distributions, i.e., points of positive probability.}

For instance, the atoms of the Borel $\sigma$-algebra of a metric space are the singletons, so, under (\ref{eq:smeas}), the atoms of $\F_t$ are the nonempty sets $\{(S_1,\dots,S_t)=s\}$, $s\in\S^t$, and can be identified with the possible values of the sample paths $(S_1,\dots,S_t)$.

\begin{lemma} \label{rem:meas} Let $\G\subseteq\F$ be a $\sigma$-algebra.

(i) If $\G$ is countably generated then $\aleph(\G)\subseteq\G$.

(ii) Any $\G$-measurable random element $Z$ with values in a measurable space whose $\sigma$-algebra separates points (in particular, any $\G$-measurable real random variable and any $\G$-measurable $Z$ with values in $(\A^m,\B(\A)^{\otimes m})$ or $(\S,\B(\S))$) is constant on atoms of $\G$.

\end{lemma}

\begin{proof}
(i) This is stated without proof in, e.g., \cite[p.~1621]{SeidenfeldSchervishKadane2001} or \cite[p.~747]{BlackwellDubins1975}, where the atom of $\omega$ is defined, equivalently, as the intersection of all $G\in\G$ containing $\omega$. As we have not found a proof in the literature, we give one in 
Appendix~\ref{sec:measproof}.

(ii) By \cite[6.3.8]{Hoffmann94}, for a measurable mapping to be constant on atoms, it suffices that the $\sigma$-algebra of its target space separates points\footnote{A $\sigma$-algebra $\mathcal C$ on a set $X$ separates points if, for any distinct $x,y\in X$, there exists $C \in \mathcal C$ such that $x\in C$ and $y \notin C$.}, which is true for the Borel $\sigma$-algebra of a metric space and for finite products of such $\sigma$-algebras.
\end{proof}

In what follows, we occasionally express $\G$-measurable random elements taking values in measurable spaces whose $\sigma$-algebras separate points as functions of the atoms of $\G$ rather than of elementary events (see Lemma~\ref{rem:meas}~(ii)): for such a random element $Z$ and an atom $\mu$ of $\G$, we denote by $Z(\mu)$ the value of $Z$ on $\mu$; as each atom of a $\sigma$-algebra $\G'\supseteq\G$ is contained in an atom of $\G$, $Z(\nu)$ is meaningful also for $\nu\in\aleph(\G')$. Conversely, we identify a function $f$ defined on $\aleph(\G)$ with the function $\omega\mapsto f(\mu_\G(\omega))$ on $\Omega$; in particular, we say that $f$ is $\G$-measurable, or belongs to $L^p(\G)$, if this function is $\G$-measurable, or belongs to $L^p(\G)$, respectively. Finally, we abbreviate $\mu_t\defined\mu_{\F_t}$, $0\leq t\leq T$.

\begin{definition} \label{def:pwloc} Let $\H\subseteq\G\subseteq\F$, and let $\varrho:L^p(\G)\rightarrow L^p(\H)$. Denote by $\L^p(\G)$ the set of real-valued $\G$-measurable random variables whose class belongs to $L^p(\G)$. A mapping $\hat\varrho:\L^p(\G)\rightarrow\L^p(\H)$ is a \emph{version} of $\varrho$ if $\hat\varrho(Y)\in\varrho(Y)$ for each $Y\in\L^p(\G)$.

A version $\hat\varrho$ is \emph{pointwise local} if, for each $\mu\in\aleph(\H)$ and each $Y,Z\in\L^p(\G)$,
\[
Y=Z\text{ everywhere on }\mu\ \Rightarrow\ \hat\varrho(Y)(\mu)=\hat\varrho(Z)(\mu),
\]
i.e., $\hat\varrho(Y)(\mu)$ depends only on the values $Y(\nu)$, $\nu\in\aleph(\G)$, $\nu\subseteq\mu$. We say that $\varrho$ is
\begin{description}
\item[(L$^\star$)] \emph{pointwise local} if it has a pointwise local version.
\end{description}
\end{definition}

\begin{remark}\label{rem:pwloc}

(i) Every pointwise local $\varrho$ is local: if $A\in\H$ and $Y,Z\in\L^p(\G)$ fulfill $Y=Z$ a.s.\ on $A$,
then $Y'\defined\charf_A Z+\charf_{A^c}Y$ fulfills $Y'=Y$ a.s.\ and $Y'=Z$ everywhere on $A$, which is a union of atoms of $\H$; hence $\varrho(Y)=\varrho(Y')=\hat\varrho(Y')=\hat\varrho(Z)=\varrho(Z)$ a.s.\ on $A$.

(ii) If $\H$ is generated by a countable partition $\{\Omega_1,\Omega_2,\dots\}$ of $\Omega$ (e.g., if $\H$ is finite, in particular if $\Omega$ is finite), then every local $\varrho$ is pointwise local. Indeed, then $\aleph(\H)=\{\Omega_1,\Omega_2,\dots\}\subseteq\H$ and
$$
\hat\varrho(Y)\defined\sum_{i:\,\P[\Omega_i]>0}\charf_{\Omega_i}\,\varrho(Y)(\Omega_i),
$$
where $\varrho(Y)(\Omega_i)$ denotes the common value of the $\H$-measurable elements of $\varrho(Y)$ on $\Omega_i$\footnote{They are constant on $\Omega_i$ by Lemma~\ref{rem:meas}~(ii) and coincide there as $\P[\Omega_i]>0$.}, is a version of $\varrho$. If $Y=Z$ on $\Omega_i$ and $\P[\Omega_i]>0$, then $\varrho(Y)=\varrho(Z)$ a.s.\ on $\Omega_i$ by (L), so $\hat\varrho(Y)(\Omega_i)=\hat\varrho(Z)(\Omega_i)$; if $\P[\Omega_i]=0$, both vanish. Hence $\hat\varrho$ is pointwise local.

\end{remark}

\subsection{Law Invariant Conditional Criteria}

An important class of pointwise local conditional criteria is formed by the law invariant ones.

\begin{definition} \label{def:i}
Let $\H\subseteq\G\subseteq\F$. A mapping
$\varrho:L^p(\G)\rightarrow L^p(\H)$ is
\begin{description}
\item[(I)] \emph{law invariant} if there exists an $\H\otimes\B(\PP(\R))$-measurable $\Phi:\Omega\times\PP(\R)\rightarrow\R$ such that, for any regular version $\P[\bullet|\H]$ and $Y\in \L^p(\G)$,
\[
\hat\varrho(Y)(\omega)\defined\Phi\bigl(\omega,\P_Y[\bullet|\H](\omega)\bigr),\qquad\omega\in\Omega,
\]
defines a version $\hat\varrho$ of $\varrho$. Here, for any $\F$-measurable random variable $X$,
\[
\P_X[B|\H]\defined \P\bigl[X^{-1}(B)|\H\bigr],\qquad B\in\B(\R),
\]
$\PP(\R)$ is the set of Borel probability measures on $\R$, and $\B(\PP(\R))$ is the $\sigma$-algebra generated by the mappings $m\mapsto m(B)$, $B\in\B(\R)$.
\end{description}
\end{definition}

\noindent Recall that, for any measurable mapping $X:(\Omega,\F)\to(\X,\mathcal K)$, a mapping $\P[X\in\bullet|\H]:\Omega\times\mathcal K\rightarrow[0,1]$ is a \emph{regular version} of the conditional probability of $X$ given $\H$ if $\P[X\in B|\H](\bullet)$ is a version of the conditional probability of $\{X\in B\}$ given $\H$ for each $B\in\mathcal K$, and it is a (probability) kernel from $(\Omega,\H)$ to $(\X,\mathcal K)$, which means that 
 $\P[X\in\bullet|\H](\omega)$ is a probability measure for each $\omega\in\Omega$ and $\P[X\in B|\H](\bullet)$ is $\H$-measurable for each $B \in \mathcal K$ (see \cite[Chapter~6]{Kallenberg02}). Note also that regularity of $\P[\bullet|\H]$ implies regularity of $\P_X[\bullet|\H]$.
Finally, recall that a regular version of $\P[X\in\bullet|\H]$ exists whenever $(\X,\mathcal K)$ is a Borel space \citep[Theorem~6.3]{Kallenberg02}; this applies also to $\P[\bullet|\H]$, which can be understood as $\P[\mathrm{Id}\in\bullet|\H]$, because $(\Omega,\F)$ is a Borel space.

\begin{remark}\label{rem:li}
(i) For any regular version $\P[\bullet|\H]$ and $Y\in\L^p(\G)$, the mapping $\omega\mapsto\P_Y[\bullet|\H](\omega)$ is $\H/\B(\PP(\R))$-measurable by the definition of $\B(\PP(\R))$; hence, $\hat\varrho(Y)$ in (I) is $\H$-measurable, and (I) only requires that $\hat\varrho(Y)=\varrho(Y)$ a.s.

(ii) As $\F$ is countably generated, any two regular versions of $\P[\bullet|\H]$ coincide outside an $\H$-measurable null set.\footnote{Indeed, $\F$ is generated by a countable algebra $\mathcal A$; for each $A\in\mathcal A$, the two versions of $\P[A|\H]$ differ only on an $\H$-measurable null set, and, outside the union $M$ of these sets, the two probability measures coincide on $\mathcal A$, hence on $\F$ by the $\pi$--$\lambda$ theorem.} Hence, by (i), if $\Phi$ fulfills (I) with one regular version, it fulfills it with any other, and the conditional criteria defined below by means of some regular version do not depend on its choice.
\end{remark}

Note that the functional $\Phi$ defining a law invariant conditional criterion may also depend on $\omega$, which allows for $\H$-measurable parameters, such as random levels (see below). In Markov decision processes, an analogous
dependence on the current state is admitted in \cite{ChengJaimungal2025}, cf.\ also the risk
transition mappings of \cite{Ruszczynski2010}. 
If $\Phi(\omega,\bullet)=\phi$ does not depend on $\omega$, then $\varrho$ is the conditional analogue of the static law invariant functional $Y\mapsto\phi(\P[Y\in\bullet])$, obtained by replacing the law of $Y$ by its conditional law \citep[Section~6.8.2, p.~384]{SDR}; such conditional lifts are studied, e.g., in \cite[Definition~4.3]{Weber2006}.
For trivial $\H$, we have $\P[\bullet|\H](\omega)=\P$ and $\Phi$ does not depend on $\omega$, so (I) is the usual law invariance $\P[Y\in\bullet]=\P[Z\in\bullet]\Rightarrow\varrho(Y)=\varrho(Z)$, strengthened by the measurability of $\Phi$.

\begin{proposition}\label{prop:lipwloc}
Let $\H\subseteq\G\subseteq\F$ with $\H$ countably generated. Then every law invariant mapping
$\varrho:L^p(\G)\rightarrow L^p(\H)$ is pointwise local.
\end{proposition}

\noindent Before proving the proposition, we state an auxiliary assertion:

\begin{lemma}\label{lem:proper}
Let $\H\subseteq\F$ be countably generated and let $\P[\bullet|\H]$ be a regular version of a conditional probability given
$\H$. Then there exists $N=N_\H \in\H$ with $\P[N]=0$ such that
\begin{equation}
\P\bigl[\mu_\H(\omega)\,\big|\,\H\bigr](\omega)=1,\qquad\omega\notin N.
\label{eq:proper}
\end{equation}
\end{lemma}

\begin{proof}
By \cite[Theorem~1]{SeidenfeldSchervishKadane2001}, there exists $C^*\in\H$ with $\P[C^*]=1$ such that $\P[A|\H](\omega)=\charf_A(\omega)$ for each $A\in\H$ and $\omega\in C^*$. Put $N\defined\Omega\setminus C^*$. For $\omega\notin N$, $\mu_\H(\omega)\in\H$ by Lemma~\ref{rem:meas}~(i) and $\omega\in\mu_\H(\omega)$, so $\P[\mu_\H(\omega)|\H](\omega)=\charf_{\mu_\H(\omega)}(\omega)=1$.
\end{proof}

Formula (\ref{eq:proper}) says that $\P[\bullet|\H]$ is \emph{proper} at each $\omega\notin N$ in the sense of \cite{BlackwellDubins1975}, i.e., $\P[A|\H](\omega)=1$ for each $A\in\H$ with $\omega\in A$ (each such $A$ contains $\mu_\H(\omega)$). This formalizes the intuitive requirement that, once we know that an event has occurred, its conditional probability should be one; the definition of regular conditional probability, however, does not prevent it from violating this for some $\omega$ (see \cite{BlackwellDubins1975}). Our setting, by the fact that $\sigma$-algebras are countably generated, guarantees that this happens only on an $\H$-measurable set of zero probability.

\begin{proof}[Proof of Proposition~\ref{prop:lipwloc}]
Let $\P[\bullet|\H]$ be a regular version, let $\hat\varrho$ be the corresponding version from (I), and denote $N=N_\H$. As $N\in\H$ and $\P[N]=0$,
$\check\varrho(Y)\defined\charf_{N^c}\hat\varrho(Y)$ defines a version of $\varrho$ as well. Let
$\mu$ be an atom of $\H$ and let $Y=Z$ everywhere on $\mu$. As $N\in\H$ is a union of atoms, either
$\mu\subseteq N$, and then $\check\varrho(Y)=\check\varrho(Z)=0$ on $\mu$, or $\mu\cap N=\emptyset$;
in the latter case, let $\omega\in\mu$, so that $\mu_\H(\omega)=\mu$ and $\omega\notin N$. By (\ref{eq:proper}), $\P[\mu^c|\H](\omega)=0$, so, for each $A\in\F$, $\P[A|\H](\omega)=\P[A\cap\mu^c|\H](\omega) + \P[A\cap\mu|\H](\omega) = \P[A\cap\mu|\H](\omega)$ (note that $\mu\in\H$ by Lemma~\ref{rem:meas}~(i)). As, for any $B \in \B(\R)$, $Y^{-1}(B)\cap\mu=Z^{-1}(B)\cap\mu$, we get
\[
\P_Y[B|\H](\omega)=\P\bigl[Y^{-1}(B)\cap\mu\,\big|\,\H\bigr](\omega)=\P\bigl[Z^{-1}(B)\cap\mu\,\big|\,\H\bigr](\omega)
=\P_Z[B|\H](\omega),\qquad B\in\B(\R),
\]
so, by (I), $\check\varrho(Y)(\omega)=\hat\varrho(Y)(\omega)=\hat\varrho(Z)(\omega)=\check\varrho(Z)(\omega)$.

Thus, $\check\varrho$, which is of the form of (I) with $\charf_{N^c}\Phi$ in place of $\Phi$, is pointwise local.
\end{proof}

Next, we list the conditional counterparts of selected criteria mentioned in the Introduction (cf.\ \cite[Section~6.8.2, Examples~6.71 and~6.72]{SDR}). Their variants with a trivial $\sigma$-algebra $\H$ may serve as definitions of the corresponding overall criteria.
 Let $\P_Y[\bullet|\H]$ be as in Definition~\ref{def:i}, with some regular $\P[\bullet|\H]$. 
Denote by $F(y|\H)\defined\P_Y\bigl[(-\infty,y]\,\big|\,\H\bigr]$, $y\in\R$, the conditional distribution
function of $Y$ given $\H$. 
\begin{equation} \label{eq:essvar}
\E(Y|\H)=\int_\R y\,\dw F(y|\H),\qquad
\mathrm{CE}_v(Y|\H)\defined v^{-1}\bigl(\E(v(Y)|\H)\bigr)=v^{-1}\Bigl(\int_\R v(y)\,\dw F(y|\H)\Bigr),
\end{equation}
\begin{equation}
\label{eq:esssup}
\esssup(Y|\H)\defined\inf\bigl\{u\in\R:F(u|\H)=1\bigr\},\qquad
\VaR_\alpha(Y|\H)\defined
\begin{cases}
-\infty, & \text{on $[\alpha=0]$},\\
\inf\bigl\{u\in\R:F(u|\H)\geq\alpha\bigr\}, & \text{on $[0<\alpha<1]$},\\
\esssup(Y|\H), & \text{on $[\alpha=1]$},
\end{cases}
\end{equation}
\begin{equation}
\cvar_\alpha(Y|\H)\defined
\begin{cases}
\displaystyle\int_\R y\,\dw F^{\alpha}(y|\H), & \text{on $[0\leq\alpha<1]$},\\[2mm]
\esssup(Y|\H), & \text{on $[\alpha=1]$},
\end{cases}
\qquad
F^{\alpha}(y|\H)\defined
\begin{cases}
0, & y<\VaR_\alpha(Y|\H),\\
\dfrac{F(y|\H)-\alpha}{1-\alpha}, & y\geq\VaR_\alpha(Y|\H),
\end{cases}
\end{equation}
\begin{equation}
\MCV_{\alpha,\lambda}(Y|\H)\defined(1-\lambda)\E(Y|\H)+\lambda\cvar_\alpha(Y|\H),
\qquad0\leq\lambda\leq1,
\label{eq:mcvdef}
\end{equation}
\begin{equation}
\MVaR_{\alpha,\lambda}(Y|\H)\defined(1-\lambda)\E(Y|\H)+\lambda\VaR_\alpha(Y|\H),
\qquad0\leq\lambda\leq1,
\label{eq:mvarcond}
\end{equation}
with $\inf\emptyset\defined\infty$ in $\esssup(Y|\H)$ and $0\cdot(\pm\infty)\defined0$ in
(\ref{eq:mcvdef}) and (\ref{eq:mvarcond}). Here, $\alpha,\lambda\triangleleft\H$, $0\leq\alpha,\lambda\leq1$. With $p$ as in Table~\ref{tab:cond},\footnote{Note that $p$ has to be $\infty$ for $\VaR_\alpha$, $\cvar_\alpha$ and, if $\lambda>0$ on $[\alpha=1]$, $\MCV_{\alpha,\lambda}$ and $\MVaR_{\alpha,\lambda}$ whenever $\P[\alpha=1]>0$; see notes~$^{e}$ and~$^{j}$ of the table.} all the formulas, with the exception of $\VaR_\alpha(Y|\H)$ and $\MVaR_{\alpha,\lambda}(Y|\H)$ (which can be $-\infty$), are finite and defined\footnote{E.g., $\E(Y|\H)$, $\mathrm{CE}_v(Y|\H)$ and $\cvar_\alpha(Y|\H)$ are infinite or undefined where $\P_Y[\bullet|\H](\omega)$ has a non-integrable tail (of $v(y)$ for $\mathrm{CE}_v$), and $\esssup(Y|\H)=\infty$ where it is unbounded from above; this may happen on a null set even for $Y\in L^\infty$, as a regular version is arbitrary there. $\VaR_\alpha(Y|\H)$, $0<\alpha<1$, is always finite.} with probability $1$, so a finite well-defined version always exists.

\begin{remark}
As $\VaR_0(Y|\H)=-\infty$, we have $F^0(\bullet|\H)=F(\bullet|\H)$, hence
$\cvar_0(Y|\H)=\E(Y|\H)$. 
\end{remark}

\begin{lemma}\label{lem:li}
Let $\H\subseteq\G\subseteq\F$. Then each conditional criterion defined in (\ref{eq:essvar})--(\ref{eq:mvarcond}) is law invariant whenever it maps $L^p(\G)$ into $L^p(\H)$ (see Table~\ref{tab:cond}).
\end{lemma}

\begin{proof} We show that all the formulas are of the form $\Phi\bigl(\omega,\P_Y[\bullet|\H](\omega)\bigr)$ with an $\H\otimes\B(\PP(\R))$-measurable $\Phi:\Omega\times\PP(\R)\rightarrow[-\infty,\infty]$, set to $0$ on the $\H\otimes\B(\PP(\R))$-measurable set where it is infinite or undefined.

By \cite[Lemma~1.41~(i)]{Kallenberg02}, applied to the probability kernel $\kappa((\omega,m),\bullet)\defined m$ from $(\Omega\times\PP(\R),\H\otimes\B(\PP(\R)))$ to $\R$, $(\omega,m)\mapsto\int f(\omega,m,y)\,m(\dw y)$ is measurable for each measurable $f\geq0$; with $f=y^\pm$ and $f=v(y)^\pm$, this covers $\E$ and $\mathrm{CE}_v$. 

Put $G_m(u)\defined m((-\infty,u])$, $m\in\PP(\R)$, $u\in\R$. By the definition of $\B(\PP(\R))$, $m\mapsto G_m(u)$ is $\B(\PP(\R))$-measurable for each $u\in\R$; hence, $(\omega,m)\mapsto G_m(u)$ and $(\omega,m)\mapsto\alpha(\omega)$ are $\H\otimes\B(\PP(\R))$-measurable. For $q(\omega,m)\defined\inf\{u\in\R:G_m(u)\geq\alpha(\omega)\}$, the monotonicity and right-continuity of $G_m$ give $\{q\leq u\}=\{(\omega,m):G_m(u)\geq\alpha(\omega)\}\in\H\otimes\B(\PP(\R))$, $u\in\R$, i.e., $q:\Omega\times\PP(\R)\rightarrow[-\infty,\infty]$ is measurable; this covers $\VaR_\alpha$ as $\VaR_\alpha=q$ (also for $\alpha=0$ and $\alpha=1$), and $\esssup$ is the case $\alpha\equiv1$. For $0<\alpha<1$, a direct computation gives $\int y\,\dw F^\alpha(y)=q+(1-\alpha)^{-1}\int(y-q)^+\,m(\dw y)$, which is measurable by the above fact with $f=(y-q(\omega,m))^+$; for $\alpha\in\{0,1\}$, $\cvar_\alpha$ equals $\E$ or $\esssup$. Finally, $\MCV_{\alpha,\lambda}$ and $\MVaR_{\alpha,\lambda}$ combine $\E$ with $\cvar_\alpha$, resp.\ $\VaR_\alpha$, using the $\H$-measurable weight $\lambda$. By Remark~\ref{rem:li}~(i), the formulas thus define versions. 
\end{proof}

Table~\ref{tab:dec} summarizes which overall criteria admit local (and pointwise local) decompositions, together with their other properties. Table~\ref{tab:cond} lists properties of their conditional counterparts.

\subsection{Coherent Conditional Criteria}

The notion of coherence naturally extends to conditional criteria. Our definition below is
that of the (coherent) conditional risk mappings of \cite[Section~6.8.2]{SDR}, going back to
\cite{RuszczynskiShapiro2006cond}, and of the one-step conditional risk measures of
\cite{Ruszczynski2010}, with convexity replaced by subadditivity, which is equivalent given
positive homogeneity.

\begin{definition}
Let $\H \subseteq \G \subseteq \F$ be $\sigma$-algebras.
We say that a mapping $\varrho:L^p(\G)\rightarrow L^p(\H)$ is
\emph{coherent} if it is monotone and, in addition,
\begin{description}
\item[(H)] \emph{positively homogeneous}, i.e., $\varrho(\lambda Y)=\lambda\varrho(Y)$ for each
$Y\in L^p(\G)$ and $\lambda\geq 0$;
\item[(S)] \emph{subadditive}, i.e., $\varrho(Y+Z)\leq\varrho(Y)+\varrho(Z)$ for each
$Y,Z\in L^p(\G)$;
\item[(T)] \emph{translation invariant}, i.e., $\varrho(Y+Z)=\varrho(Y)+Z$ for each
$Y\in L^p(\G)$ and $Z\in L^p(\H)$.
\end{description}
\end{definition}

\begin{proposition}\label{prop:cohloc}
Let $1\leq p\leq\infty$. Every coherent mapping $\varrho:L^p(\G)\rightarrow L^p(\H)$ is local
and normalized.
\end{proposition}

\begin{proof}
\emph{Normalization.} Let $X\in L^p(\H)$. By (T), $\varrho(X)=\varrho(0+X)=\varrho(0)+X$.
By (H) with $\lambda=0$, $\varrho(0)=\varrho(0\cdot 0)=0\cdot\varrho(0)=0$. Hence $\varrho(X)=X$.

\emph{Locality.} Let $A\in\H$ and $Y,Z\in L^p(\G)$ with $Y=Z$ on $A$.
If $p<\infty$, note that (H) and (S) imply convexity, so $\varrho$ fulfills (R'1)--(R'4) of
\cite{SDR}; hence, by \cite[Theorem~6.70]{SDR}, $\varrho(\charf_A V)=\charf_A\varrho(V)$ for each
$V\in L^p(\G)$. As $\charf_A Y=\charf_A Z$ a.s., Lemma~\ref{lem:aseq} gives
$\charf_A\varrho(Y)=\varrho(\charf_A Y)=\varrho(\charf_A Z)=\charf_A\varrho(Z)$ a.s.
If $p=\infty$, put $c\defined\|Y-Z\|_\infty$. Then $Z\leq Y+c\charf_{A^c}$ a.s., so, by (M) and (T),
$\varrho(Z)\leq\varrho(Y)+c\charf_{A^c}$, hence, $\varrho(Z)\leq\varrho(Y)$ a.s. on $A$.
By symmetry, $\varrho(Y)=\varrho(Z)$ a.s. on $A$.
\end{proof}

\begin{remark}\label{rem:cohpwloc}
It is not clear whether every coherent mapping is pointwise local.
\end{remark}

\begin{remark}\label{rem:cohnotli}

A coherent mapping need not be law invariant: consider $\Omega=[0,1]$ with the Lebesgue measure,
$D\defined2\charf_{[1/2,1]}$ and $\varrho(Y)\defined\E(DY)$, $Y\in L^1$ with $\H$ trivial. As $D\geq0$ and $\E D=1$,
$\varrho$ is monotone, linear and translation invariant, hence coherent. However,
$\charf_{[0,1/2)}$ and $\charf_{[1/2,1]}$ have the same distribution while
$\varrho(\charf_{[0,1/2)})=0\neq1=\varrho(\charf_{[1/2,1]})$: $\varrho$ is the expectation under the
uniform distribution on $[\frac12,1]$, so it distinguishes losses also by the states in which
they occur.
\end{remark}

\begin{table}[ht]
\centering
\renewcommand{\arraystretch}{1.35}
\begin{tabular}{@{}llcccl@{}}
\toprule
 & $\rho(Y)$ & min.\ $p$ & monotone & coherent & local decomposition $\varrho_t(X)$\\
\midrule
expectation & $\E Y$ & $1$ & \checkmark$^\star$ & \checkmark & $\E(X|\F_t)^{a}$\\
worst case & $\esssup Y$ & $\infty$ & \checkmark & \checkmark & $\esssup(X|\F_t)^{a}$\\
expected utility$^{b}$ & $v^{-1}(\E v(Y))$ & dep.$^{b}$ & \checkmark$^\star$ & $\times$ & $v^{-1}\bigl(\E(v(X)|\F_t)\bigr)^{a}$\\
nested coherent & $\varrho_0(\varrho_1(\cdots\varrho_T(Y)\cdots))$ & dep.$^{c}$ & \checkmark & \checkmark & $\varrho_t$ coherent (by definition)$^{d}$\\
\midrule
Value at Risk & $\VaR_\alpha(Y)$ & $0$ & \checkmark & $\times$ & none in general$^{e}$\\
mean--$\VaR$ & $\MVaR_{\alpha,\lambda}(Y)$, $0<\lambda<1$ & $1$ & \checkmark$^\star$ & $\times$ & none in general$^{e}$\\
Conditional $\VaR$ & $\cvar_\alpha(Y)$ & $1$ & \checkmark & \checkmark & none in general$^{e}$\\
mean--$\cvar$ & $\MCV_{\alpha,\lambda}(Y)$, $0<\lambda<1$ & $1$ & \checkmark$^\star$ & \checkmark & none in general$^{e}$\\
coherent (general) & $\rho(Y)$ & dep.$^{c}$ & \checkmark & \checkmark & none in general$^{f}$\\
\bottomrule
\end{tabular}

\smallskip
\parbox{\linewidth}{\footnotesize
Min.\ $p$: the smallest $p$ such that $\rho$ is finite on $L^p(\F)$ ($L^0$ being the space of all
random variables). Monotone: \checkmark\ (M), \checkmark$^\star$ (M$^\star$), $\times$ neither.
Coherent: $\rho$ (and the listed $\varrho_t$). Local decomposition: into monotone local step
criteria $\varrho_t$, $0\leq t\leq T$, while ``none'' excludes even decompositions into monotone
mappings fulfilling (L) only.
$^{a}$~Pointwise local, as law invariant with $\F_t$ countably generated
(Proposition~\ref{prop:lipwloc}).
$^{b}$~See the certainty equivalent in Table~\ref{tab:cond}, with trivial $\H$; e.g.,
$v(y)=e^{\gamma y}$, $\gamma>0$, gives the entropic risk measure.
$^{c}$~Depends on the $\varrho_t$, resp.\ on $\rho$; e.g., $p=1$ for (nested) $\cvar$, $p=\infty$
for (nested) $\esssup$.
$^{d}$~Local by Proposition~\ref{prop:cohloc}; pointwise local if, e.g., the $\varrho_t$ are law
invariant (Proposition~\ref{prop:lipwloc}) or each $\F_t$ is generated by a countable partition,
e.g., if $\Omega$ is finite (Remark~\ref{rem:pwloc}~(ii)); open in general
(Remark~\ref{rem:cohpwloc}).
$^{e}$~See the counterexamples in Appendix~\ref{sec:ce} ($\cvar_\alpha=\MCV_{\alpha,1}$, $\VaR_\alpha=\MVaR_{\alpha,1}$).
$^{f}$~Exceptions include $\E$ and $\esssup$.
}
\caption[Criteria and their local decompositions]{Criteria $\rho:L^p(\F)\rightarrow\R$ and their
local decompositions.}
\label{tab:dec}
\end{table}

\begin{table}[ht]
\centering
\renewcommand{\arraystretch}{1.35}
\begin{tabular}{@{}llccccccccc@{}}
\toprule
 & $\varrho(Y)$ & min.\ $p$ & (M) & (T) & (H) & (S) & (N) & (L) & (U) & (I)\\[-1.2ex]
 & & & \multicolumn{4}{c}{\upbracefill} & & & & \\[-1.6ex]
 & & & \multicolumn{4}{c}{\footnotesize coherent} & & & & \\
\midrule
conditional expectation & $\E(Y|\H)$ & $1$ & \checkmark$^\star$ & \checkmark & \checkmark & \checkmark & \checkmark & \checkmark$^\star$ & \checkmark & \checkmark\\
conditional worst case & $\esssup(Y|\H)$ & $\infty$ & \checkmark & \checkmark & \checkmark & \checkmark & \checkmark & \checkmark$^\star$ & $\times^{a}$ & \checkmark\\
certainty equivalent$^{b}$ & $v^{-1}\bigl(\E(v(Y)|\H)\bigr)$ & dep.$^{c}$ & \checkmark$^\star$ & $\times^{d}$ & $\times$ & $\times$ & \checkmark & \checkmark$^\star$ & \checkmark & \checkmark\\
conditional $\VaR$ & $\VaR_\alpha(Y|\H)$ & $0^{e}$ & \checkmark & \checkmark & \checkmark & $\times$ & \checkmark & \checkmark$^\star$ & $\times^{f}$ & \checkmark\\
conditional mean--$\VaR^{g}$ & $\MVaR_{\alpha,\lambda}(Y|\H)$ & $1^{h}$ & \checkmark$^{i}$ & \checkmark & \checkmark & $\times$ & \checkmark & \checkmark$^\star$ & $\times^{f}$ & \checkmark\\
conditional $\cvar$ & $\cvar_\alpha(Y|\H)$ & $1^{j}$ & \checkmark & \checkmark & \checkmark & \checkmark & \checkmark & \checkmark$^\star$ & \checkmark$^{k}$ & \checkmark\\
conditional mean--$\cvar^{g}$ & $\MCV_{\alpha,\lambda}(Y|\H)$ & $1^{j}$ & \checkmark$^{i}$ & \checkmark & \checkmark & \checkmark & \checkmark & \checkmark$^\star$ & \checkmark$^{k}$ & \checkmark\\
coherent (general) & -- & dep. & \checkmark & \checkmark & \checkmark & \checkmark & \checkmark$^{l}$ & \checkmark$^{m}$ & \checkmark$^{n}$ & $\times^{o}$\\
\bottomrule
\end{tabular}

\smallskip
\parbox{\linewidth}{\footnotesize
Min.\ $p$: the smallest $p$ such that $\varrho$ maps $L^p(\G)$ into $L^p(\H)$.
(M) monotone, \checkmark$^\star$ strictly; (T) translation invariant; (H) positively homogeneous;
(S) subadditive; (N) normalized; (L) local, \checkmark$^\star$ pointwise; (U) upper continuous; (I) law invariant.
In counterexamples, $\Omega=[0,1]$ with the Lebesgue measure and $\H$ is trivial.
$^{a}$~$\charf_{[0,1/n]}\downarrow0$ a.s., but $\esssup\charf_{[0,1/n]}=1$.
$^{b}$~$v$ continuous and strictly increasing.
$^{c}$~Depends on $v$. Any $v$ works for $p=\infty$, as
$-\esssup(-Y|\H)\leq\mathrm{CE}_v(Y|\H)\leq\esssup(Y|\H)$. For $p<\infty$, $v(Y)\in L^1$ for each
$Y\in L^p(\G)$ is needed for finiteness, but it does not imply $\mathrm{CE}_v(Y|\H)\in L^p(\H)$ in
general, even for $p=1$. It does if $p=1$ and $v$ is convex, as then
$\E(Y|\H)\leq\mathrm{CE}_v(Y|\H)\leq\bigl(\E(v(Y)|\H)-v(0)\bigr)/v'_+(0)$ by Jensen's inequality
and the supporting line at $0$; similarly for concave $v$. For any $p<\infty$,
$a|y|^p-b\leq|v(y)|\leq A|y|^p+B$ with $a>0$ suffices, as then
$|\mathrm{CE}_v(Y|\H)|^p\leq\bigl(|\E(v(Y)|\H)|+b\bigr)/a$.
$^{d}$~Unless $v$ is affine or exponential.
$^{e}$~For $0<\alpha<1$ a.s.; $\VaR_0(\bullet|\H)=-\infty$, $\VaR_1(\bullet|\H)=\esssup(\bullet|\H)$.
$^{f}$~$\charf_{(1/2-1/n,1]}\downarrow\charf_{[1/2,1]}$, but $\VaR_{1/2}$ equals $1$ on the former
and $0$ on the latter; likewise for $\MVaR_{1/2,\lambda}$.
$^{g}$~With $\P[0<\lambda<1]>0$, excluding the cases $\lambda\equiv0$ and $\lambda\equiv1$ listed above.
$^{h}$~For $0<\alpha<1$ a.s.
$^{i}$~Strictly if $\lambda<1$ a.s.
$^{j}$~If $\esssup\alpha<1$, as then
$|\cvar_\alpha(Y|\H)|,|\MCV_{\alpha,\lambda}(Y|\H)|\leq\E(|Y|\,|\H)/(1-\alpha)$; if only $\alpha<1$
a.s., $\cvar_\alpha(Y|\H)$ is finite but need not be integrable; $\cvar_1=\esssup$ requires
$p=\infty$.
$^{k}$~If $\esssup\alpha<1$ (Proposition~\ref{prop:cohuc}); $\cvar_1=\esssup$ violates (U).
$^{l}$~Proposition~\ref{prop:cohloc}.
$^{m}$~Local by Proposition~\ref{prop:cohloc}; pointwise local if $\H$ is generated by a countable
partition (Remark~\ref{rem:pwloc}~(ii)) or under (I) (Proposition~\ref{prop:lipwloc}); open in
general (Remark~\ref{rem:cohpwloc}).
$^{n}$~For $p<\infty$ (Proposition~\ref{prop:cohuc}); fails for $\esssup(\bullet|\H)$.
$^{o}$~E.g., $\varrho(Y)=\E(DY)$, $D=2\charf_{[1/2,1]}$ (Remark~\ref{rem:cohnotli}).
}
\caption[Conditional criteria]{Conditional criteria
$\varrho:L^p(\G)\rightarrow L^p(\H)$, $\H\subseteq\G$, and their properties.}
\label{tab:cond}
\end{table}

Unfortunately, neither coherence nor law invariance of $\rho$ guarantees the existence of a monotone local decomposition:
the counterexample in Appendix~\ref{sec:ce} shows that $\VaR$, $\MVaR$, $\cvar$ and $\MCV$ need not possess a
monotone local decomposition. \cite{Shapiro2012} even shows that, in a special discrete
setting (a scenario tree with equally likely scenarios), once a law invariant coherent $\rho$ is a
composition of law invariant coherent step mappings, it is either $\rho=\E$ or $\rho=\esssup$.

\subsection{Upper Continuous Conditional Criteria}

Later on, we will also need the following continuity assumption.

\begin{definition} A mapping $\varrho:L^p(\G) \rightarrow L^p(\H)$, $\H \subseteq \G \subseteq \F$, is
\begin{description}
\item[(U)] \emph{upper continuous} if, for any $Y,Y_1,Y_2,\dots \in L^p(\G)$, $Y_n \downarrow Y$ a.s.\ implies $\varrho(Y_n) \rightarrow \varrho(Y)$ a.s.
\end{description}
\end{definition}

\begin{proposition}\label{prop:cohuc}
Let $1\leq p<\infty$. Every coherent mapping $\varrho:L^p(\G)\rightarrow L^p(\H)$,
$\H\subseteq\G \subseteq \F$, is upper continuous.
\end{proposition}

\begin{proof}
Let $Y_n\downarrow Y$ a.s., $Y,Y_1,Y_2,\dots\in L^p(\G)$, and put $D_n\defined Y_n-Y$. By (H),
$\varrho(0)=0$; hence, by (M), the sequence $\bigl(\varrho(D_n)\bigr)$ is a.s.\ nonincreasing and
nonnegative and, by (M) and (S),
\[
0\leq\varrho(Y_n)-\varrho(Y)=\varrho(Y+D_n)-\varrho(Y)\leq\varrho(D_n)\qquad\text{a.s.}
\]
It therefore suffices to show that $L\defined\lim_{n}\varrho(D_n)=0$ a.s.

The functional $\varphi(Z)\defined\E\varrho(Z)$, $Z\in L^p(\G)$, is real valued (as
$L^p(\H)\subseteq L^1(\H)$), monotone by (M) and convex by (H) and (S); hence $\varphi$ is norm
continuous by \cite[Proposition~6.6]{SDR}. As $0\leq D_n^p\leq D_1^p$ and $D_n\to0$ a.s., the dominated convergence theorem \citep[Theorem~7.35]{SDR} gives $\|D_n\|_p^p=\E D_n^p\to0$,
i.e., $D_n\to0$ in $L^p(\G)$; as $\varphi$ is norm continuous and $\varphi(0)=\E\varrho(0)=0$,
we get $\E\varrho(D_n)=\varphi(D_n)\to\varphi(0)=0$. As $0\leq L\leq\varrho(D_n)$ a.s.\ for each $n$,
$\E L\leq\E\varrho(D_n)\to0$; hence $L=0$ a.s.

\end{proof}

\begin{remark}
The proof uses only (M), (H) and (S). The assumption $p<\infty$ cannot be dropped:
$\esssup(\bullet|\H)$ is coherent on $L^\infty(\G)$ but not upper continuous, see note~a to Table~\ref{tab:cond}.
\end{remark}

\section{Dynamic Programming Equations}
\label{sec:dpe}

Consider the decision problem
\begin{equation}
V = \inf_{\pi \in \Pi} \rho(Y_\pi).
\label{eq:nn}
\end{equation}
While simpler versions of such a problem can be solved directly, e.g., by means of the deterministic equivalent, methods for solving more complicated versions usually rely on a decomposition of the problem into subproblems according to time, called dynamic programming equations (DPEs). In this paper, we distinguish two forms of DPEs: the weak form, formulated on the space of policies, and the strong form, which corresponds to the most usual form of the DPEs, in which optimal decisions are found pointwise.

In this section, we generalize the results of \cite{Shapiro2017}, who deals with the interchangeability of minimization and monotone risk functionals: he shows that, under suitable assumptions, the infimum of the functional over decision rules equals the functional applied to the pointwise infimum, and pointwise optimal decisions form an optimal decision rule if measurable; if the functional is strictly monotone, every optimal decision rule is pointwise optimal, i.e., the two problems have the same solutions. Consequently, Shapiro shows that, for criteria composed of monotone translation invariant step mappings on a finite probability space, solutions of the DPEs are optimal and, if the step mappings are strictly monotone, a policy is optimal if and only if it solves the DPEs. 

Similarly, except for control-dependent transition probabilities, we generalize the finite-horizon results of \cite{Ruszczynski2010}, who formulates DPEs and solution algorithms for Markov decision processes with criteria composed of coherent step mappings. We show that (strong) DPEs hold for a wider class of step criteria.

We also discuss the case when no exact solution of the strong DPEs is known: under additional assumptions, $\epsilon$-optimal solutions of the step problems yield a $(T+1)\epsilon$-optimal solution of the whole problem.

Throughout this section, we assume that $\rho$ is decomposed into monotone $\varrho_0,\dots,\varrho_T$ according to $(\F_t)$.

\subsection{Weak DP Equations}

\begin{definition} We call the following collection of mappings the \emph{weak dynamic programming equations} (weak DPEs):
\begin{equation}
W_t:\bar \Pi_{t-1} \rightarrow L^p(\F_t), \quad
W_t(\bar \pi_{t-1}) = \essinf_{\bar \pi_{t} \in \Pi_t(\bar \pi_{t-1})} \varrho_t(W_{t+1}(\bar \pi_t)), \quad 0 \leq t \leq T,
\label{eq:na}
\end{equation}
with $W_{T+1}(\pi) \defined Y_\pi$, $\pi\in\bar\Pi_T=\Pi$ and $W_0(())$ abbreviated as $W_0$, where
$$
\bar \Pi_{t} \defined \{
(\pi_0,\ldots,\pi_{t}):\pi \in \Pi\}, \quad 0 \leq t \leq T,
\qquad
\bar \Pi_{-1}\defined \{()\}\footnote{A singleton containing the empty sequence.}$$
and
$$
\Pi_t(\bar \pi_{t-1}) \defined \{\varpi \in \bar \Pi_t:
(\varpi_0,\dots,\varpi_{t-1})=\bar \pi_{t-1}
 \}, \qquad 
\bar \pi_{t-1} \in \bar \Pi_{t-1},\quad 0\leq t\leq T.
$$
\end{definition}

The weak DPEs are well defined as long as the essential infima in (\ref{eq:na}), which always exist but may equal $-\infty$ with positive probability, belong to $L^p(\F_t)$, which is the case under the assumptions of Theorem~\ref{thm:nn}, Theorem~\ref{thm:strong} (see (\ref{eq:wu}) in its proof) and Theorem~\ref{thm:unsolved}, all below.

Recall that $\underline X=\essinf_{X\in\mathcal X}X$ is the a.s.\ greatest lower bound of a family $\mathcal X$ of random variables, i.e.,
\[
\underline X\le X \ \text{a.s. for all }X\in\mathcal X,
\qquad
\bigl[ Z\le X \ \text{a.s. for all }X\in\mathcal X \bigr]
\Rightarrow
Z\le \underline X \ \text{a.s.}
\]
for each random variable $Z$; $\underline X$ is the infimum of a countable subfamily of $\mathcal X$, hence it is $\G$-measurable whenever all $X\in\mathcal X$ are \citep[Appendix~A.5]{FollmerSchied2011}.

\begin{theorem}\label{thm:nn}
Assume, recursively for $t=T, T-1,\dots, 0$, that, for each $\bar \pi_{t-1} \in \bar \Pi_{t-1}$, there exists $x_t(\bar \pi_{t-1}) \in \Pi_{t}(\bar \pi_{t-1})$ which is a.s.\ optimal in (\ref{eq:na}) parametrized by $\bar \pi_{t-1}$, i.e., $\varrho_t(W_{t+1}(x_t(\bar \pi_{t-1})))=W_t(\bar \pi_{t-1})$ a.s. Then

(i) $-\infty < W_0 = V < \infty$,

(ii)  $\hat x \defined x_T(x_{T-1}(\dots(x_0)\dots))$ is an optimal solution of (\ref{eq:nn}),

(iii) if, in addition, $\varrho_t$, $0 \leq t \leq T$, are strictly monotone and $\pi \in \Pi$ is optimal in (\ref{eq:nn}), then, for each $0 \leq t \leq T$, $\bar \pi_t$ is a.s.\ optimal in (\ref{eq:na}) parametrized by $\bar \pi_{t-1}$.
\end{theorem}

\begin{proof} 
(i) and (ii): For any $0 \leq t \leq T$ and $\bar \pi_{t-1} \in \bar \Pi_{t-1}$, put
\begin{equation}
V_t(\bar \pi_{t-1}) \defined \essinf_{\varpi \in P_t(\bar \pi_{t-1})} \rho_t( Y_\varpi),
\label{eq:vdef}
\end{equation}
where
\begin{equation}\label{eq:pdef}
P_t(\bar \pi_{t-1}) \defined \{ \varpi \in \Pi: \bar \varpi_{t-1} = \bar \pi_{t-1}\},
\end{equation}
and put
$$
y_t(\bar \pi_{t-1})\defined
x_T(x_{T-1}(\dots(x_t(\bar \pi_{t-1}))\dots)).
$$
Clearly, $y_t(\bar \pi_{t-1})\in P_t(\bar \pi_{t-1})$.
We prove, by backward induction, that, for any $0\leq t \leq T$ and any $\bar \pi_{t-1} \in \bar \Pi_{t-1}$,
\begin{equation}
V_t(\bar \pi_{t-1}) = W_t(\bar \pi_{t-1})=\rho_t(Y_{y_t(\bar \pi_{t-1})})\quad\text{ a.s.}
\label{eq:indvw}
\end{equation}
For $t=T$, (\ref{eq:indvw}) follows from the definitions (note that $P_T(\bar \pi_{T-1})=\Pi_T(\bar \pi_{T-1})$, $\rho_T=\varrho_T$ and $y_T=x_T$) and the a.s.\ optimality of $x_T(\bar \pi_{T-1})$.

Let $0 \leq t < T$ and assume (\ref{eq:indvw}) to hold for $t+1$ in place of $t$. Let $\bar \pi_{t-1} \in \bar \Pi_{t-1}$. We have
$$
V_{t}(\bar \pi_{t-1})
=\essinf_{\sigma \in P_t(\bar \pi_{t-1})} \varrho_t(\rho_{t+1}(Y_\sigma))
\stackrel{a.s.}\geq \essinf_{\varpi \in \Pi_t(\bar \pi_{t-1})}  \varrho_t(V_{t+1}(\varpi))
$$
$$
\stackrel{a.s.}=\essinf_{\varpi \in \Pi_t(\bar \pi_{t-1})} \varrho_t(W_{t+1}(\varpi))
\stackrel{a.s.}=
\underbrace{
\varrho_t(W_{t+1}(x_{t}(\bar \pi_{t-1})))
}_{\stackrel{a.s.}=W_t(\bar \pi_{t-1})}
\stackrel{a.s.}=\rho_t(Y_{y_{t+1}(x_{t}(\bar \pi_{t-1}))})
\stackrel{a.s.}\geq
V_t(\bar \pi_{t-1}),
$$
which proves (\ref{eq:indvw}). Here we have used Lemma~\ref{lem:aseq} repeatedly; moreover, at the first inequality, the monotonicity of $\varrho_t$ and the facts that, for each $\sigma\in P_t(\bar\pi_{t-1})$, $\bar\sigma_t\in\Pi_t(\bar\pi_{t-1})$ and $\rho_{t+1}(Y_\sigma)\geq V_{t+1}(\bar\sigma_t)$ a.s.\ (as $\sigma\in P_{t+1}(\bar\sigma_t)$), where $V_{t+1}(\bar\sigma_t)\in L^p(\F_{t+1})$ by the induction assumption; at the last inequality, the fact that
$y_{t+1}(x_{t}(\bar \pi_{t-1}))=y_t(\bar \pi_{t-1})\in P_t(\bar\pi_{t-1})$.

Applying (\ref{eq:indvw}) to $t=0$ proves (i) and (ii), as $V_0=V$, $y_0=\hat x\in\Pi$ and $\rho(Y_{\hat x})\in\R$.

\noindent (iii): Put $\rho_{T+1}(Y)\defined Y$ and $y_{T+1}(\pi)\defined\pi$; then (\ref{eq:vdef}) and (\ref{eq:indvw}) extend trivially to $t=T+1$ (with $P_{T+1}(\pi)=\{\pi\}$). 

We proceed by contradiction.
Let $\pi\in\Pi$ be optimal in (\ref{eq:nn}) and let there exist $0\leq t\leq T$ such that $\bar \pi_t$ is not a.s.\ optimal in
(\ref{eq:na}) parametrized by $\bar \pi_{t-1}$. 

Put $\varpi \defined x_t(\bar \pi_{t-1})$. As $\varpi$ is a.s.\ optimal, $\bar\pi_t\in\Pi_t(\bar\pi_{t-1})$ and $\bar \pi_t$ is not a.s.\ optimal, we have
$\varrho_{t}(W_{t+1}(\varpi)) \leq
\varrho_{t}(W_{t+1}(\bar \pi_{t}))$ a.s., the inequality being strict with positive probability. Hence, by (\ref{eq:indvw}) for $t+1$, Lemma~\ref{lem:aseq}, the fact that $\pi\in P_{t+1}(\bar\pi_t)$ and the monotonicity of $\varrho_t$,
\begin{equation*}
\rho_{t}(Y_{y_{t+1}(\varpi)}) = \varrho_{t}(W_{t+1}(\varpi)) \leq \varrho_{t}(W_{t+1}(\bar \pi_t))
=\varrho_{t}(V_{t+1}(\bar \pi_t))
\leq \varrho_t(\rho_{t+1}(Y_\pi)) = \rho_{t}(Y_\pi)\quad\text{a.s.},
\end{equation*}
the first inequality being strict with positive probability. By the strict monotonicity of $\varrho_0,\dots,\varrho_{t-1}$ (for $t=0$, nothing is needed, as $\rho_0=\rho$ is real valued), this gives
$$\rho(Y_{y_{t+1}(\varpi)}) < \rho(Y_\pi),
$$
which, as $y_{t+1}(\varpi)=y_t(\bar\pi_{t-1})\in\Pi$, contradicts the optimality of $\pi$.
\end{proof}

\begin{remark}\label{rem:strictmon}
Strict monotonicity in Theorem~\ref{thm:nn}~(iii) cannot be weakened to monotonicity. Consider $T=1$ and
$$
\Omega=\{u,d\},\qquad
\P(u)=\P(d)=\frac12,\qquad
\F_0=\{\varnothing,\Omega\},\qquad
\F_1=\F=2^\Omega.
$$
Assume that the time-$0$ decision is fixed (we omit it in what follows). At time $1$, the decision maker chooses either $R$ or $S$, with the value of $y$ determined by the following table:
$$
\begin{array}{c|cc}
& u & d  \\ \hline
R & 1 & 2 \\
S & 0 & 3 \\
\end{array}.
$$
Thus, the four admissible policies $(\pi_1(u),\pi_1(d))\in\{RR,RS,SR,SS\}$ give
$$
Y_{RR}=(1,2),\quad
Y_{RS}=(1,3),\quad
Y_{SR}=(0,2),\quad
Y_{SS}=(0,3).
$$
Let
$
\varrho_1(X)=X$ and
$\varrho_0(X)=\max(X(u),X(d)).
$
Both mappings are monotone, but $\varrho_0$ is not strictly monotone. Indeed,
$
Y_{SR}\leq Y_{RR}$ and
$\P(Y_{SR}<Y_{RR})=\frac12,
$
while
$
\rho(Y_{SR})=\rho(Y_{RR})=2.
$
The values of the four policies are
$
\rho(Y_{RR})=\rho(Y_{SR})=2$ and
$\rho(Y_{RS})=\rho(Y_{SS})=3,
$
so $RR$ (as well as $SR$) is optimal in \eqref{eq:nn}. However,
$
W_1(\bar\pi_0)(u)=\min\{1,0\}=0$ and
$W_1(\bar\pi_0)(d)=\min\{2,3\}=2,
$
so the only a.s.\ optimal solution of (\ref{eq:na}) for $t=1$ is $SR$; in particular, $RR$ is not.
\end{remark}

\subsection{Strong DP Equations}

In this subsection, we discuss DPEs in the usual sense, in which the decision at time $t$ depends only on the controls taken so far and on the events that have happened up to $t$; in particular, it does not depend on what would have been decided on events which did not happen, a dependence which is possible in the weak DPEs, where $x_t(\bar\pi_{t-1})$ depends on the entire decision rules $\bar\pi_{t-1}$. In the DP literature, the history is often accumulated into a single vector called the state, so that the decision depends only on the state and the past controls, or only on the state if it also reflects the past controls. To accommodate the general description of the information flow by a filtration, we formulate the DPEs in terms of the atoms of the filtration instead: by Lemma~\ref{rem:meas}~(ii), every $\F_t$-measurable decision is constant on each atom of $\F_t$, i.e., it is a function of the atom. Under (\ref{eq:smeas}), the atoms of $\F_t$ correspond to the possible values of $(S_1,\dots,S_t)$, so our DPEs become the usual ones, with the history $\bar a_{t-1}$ of the controls taken up to and including time $t-1$ and $(S_1,\dots,S_t)$ playing the role of the state. As atoms may have probability zero, the strong DPEs are formulated with versions $\hat\varrho_t$ of the step criteria, which Theorem~\ref{thm:strong} requires to be pointwise local, see (L$^\star$).

Now we can formulate the strong DPEs.

\begin{definition} \label{def:sdpe} Let $\hat\varrho_t$ be a pointwise local version of $\varrho_t$, $0\leq t\leq T$. We call the following collection of mappings the \emph{strong dynamic programming equations} (strong DPEs):
\begin{equation}
U_t(\bar a_{t-1})(\mu) = \inf_{a_t\in A_t(\bar a_{t-1},\mu)} \hat\varrho_t(U_{t+1}((\bar a_{t-1},a_t)))(\mu), \qquad \mu\in\aleph(\F_t),\ \bar a_{t-1}\in\bar A_{t-1}(\mu),\quad 0 \leq t \leq T,\label{eq:sd}
\end{equation}
with $U_{T+1}(\bar a_T)(\omega)\defined y(\bar a_T,\omega)$, $\omega\in\Omega$, $\bar a_T\in\bar A_T(\{\omega\})$, and $U_0(())(\Omega)$ abbreviated as $U_0$,
$$
\bar A_t(\mu)\defined\{\bar\pi_t(\mu):\bar\pi_t\in\bar\Pi_t\},\quad \mu\in\aleph(\F_s),\ t\leq s\leq T+1,\ 0\leq t\leq T,
\qquad
\bar A_{-1}(\mu)\defined\{()\},
$$
and
$$
A_t(\bar a_{t-1},\mu)\defined\{a_t\in\A:(\bar a_{t-1},a_t)\in\bar A_t(\mu)\},\qquad
\mu\in\aleph(\F_t),\ \bar a_{t-1}\in\bar A_{t-1}(\mu),\quad 0\leq t\leq T.
$$
\end{definition}

\begin{remark}\label{rem:sdwd}
The definition is correct as long as, recursively for $t=T,T-1,\dots,0$, for each $\mu\in\aleph(\F_t)$, $\bar a_{t-1}\in\bar A_{t-1}(\mu)$ and $a_t\in A_t(\bar a_{t-1},\mu)$, $U_{t+1}((\bar a_{t-1},a_t))$ coincides on $\mu$ with some $Z\in\L^p(\F_{t+1})$; then $\hat\varrho_t(U_{t+1}((\bar a_{t-1},a_t)))(\mu)\defined\hat\varrho_t(Z)(\mu)$, which does not depend on the choice of $Z$ by pointwise locality.
\end{remark}

\begin{theorem} \label{thm:strong}
For each $0\leq t\leq T$, let $\hat\varrho_t$ be a pointwise local version of $\varrho_t$, let $U_t$ be defined by (\ref{eq:sd}) with these versions, and let the definition be correct in the sense of Remark~\ref{rem:sdwd}. Assume that, for each $0 \leq t \leq T$, $\mu\in\aleph(\F_t)$ and $\bar a_{t-1} \in \bar A_{t-1}(\mu)$, there exists $\alpha_t(\bar a_{t-1},\mu)\in A_t(\bar a_{t-1},\mu)$ optimal in (\ref{eq:sd}) parametrized by $\bar a_{t-1}$ and $\mu$, i.e., attaining the infimum, and that, for each $1\leq t\leq T$, $\omega\mapsto\alpha_t(\varpi(\omega),\mu_t(\omega))$ is $\F_t$-measurable whenever the history $\varpi$ is an $\F_{t-1}$-measurable random vector with $\varpi(\omega)\in\bar A_{t-1}(\mu_t(\omega))$, $\omega\in\Omega$. Then

(i) $-\infty < U_0 = V < \infty$,

(ii) the policy $\xi=(\xi_0,\dots,\xi_T)$ given recursively by $\xi_t(\mu) \defined \alpha_t(\bar\xi_{t-1}(\mu),\mu)$, $\mu\in\aleph(\F_t)$, $0\leq t\leq T$, where $\bar\xi_{-1}\defined()$, is optimal in (\ref{eq:nn}),

(iii) if, in addition, $(\varrho_t)$ are strictly monotone and $\pi\in\Pi$ is optimal in (\ref{eq:nn}), then, for each $0\leq t \leq T$, there exists a null set $N_t\in\F_t$ such that, for each atom $\mu$ of $\F_t$ with $\mu\cap N_t=\emptyset$, $\pi_t(\mu)$ is optimal in (\ref{eq:sd}) parametrized by $\bar \pi_{t-1}(\mu)$ and $\mu$.
\end{theorem}

\begin{proof} For $0\leq t\leq T$ and each $\F_{t-1}$-measurable $\varpi$ with $\varpi(\mu)\in\bar A_{t-1}(\mu)$, $\mu\in\aleph(\F_t)$ (in particular, each $\varpi\in\bar\Pi_{t-1}$; for $t=0$, $\varpi=()$), put
$$
x_t(\varpi)(\mu)\defined(\varpi(\mu),\alpha_t(\varpi(\mu),\mu)),\qquad\mu\in\aleph(\F_t).
$$
By the measurability assumption (for $t=0$, trivially), the last component $\omega\mapsto\alpha_t(\varpi(\omega),\mu_t(\omega))$ of $x_t(\varpi)$ is $\F_t$-measurable and, as $\alpha_t(\varpi(\mu),\mu)\in A_t(\varpi(\mu),\mu)$, $x_t(\varpi)(\mu)\in\bar A_t(\mu)$, i.e., $x_t(\varpi)$ coincides on $\mu$ with some $\bar\pi_t\in\bar\Pi_t$ and thus fulfills the constraint at $t$ on $\mu$, $\mu\in\aleph(\F_t)$. As $\bar A_t(\nu)=\bar A_t(\mu)$ for each atom $\nu\subseteq\mu$ of $\F_{t+1}$, $x_t(\varpi)$ meets the requirements on $\varpi$ with $t+1$ in place of $t$. Consequently, for $\bar\pi_{t-1}\in\bar\Pi_{t-1}$, $x_T(x_{T-1}(\dots x_{t+1}(x_t(\bar\pi_{t-1}))\dots))\in\Pi$, so $x_t(\bar\pi_{t-1})\in\bar\Pi_t$, i.e., $x_t(\bar\pi_{t-1})\in\Pi_t(\bar\pi_{t-1})$.

By induction in $t$, $\bar\xi_t=x_t(\bar\xi_{t-1})\in\bar\Pi_t$, $0\leq t\leq T$, so the policy $\xi$ of (ii) equals $x_T(x_{T-1}(\dots(x_0)\dots))$. For $0\leq t\leq T+1$ and $\bar\pi_{t-1}\in\bar\Pi_{t-1}$, put
$$
\tilde W_t(\bar\pi_{t-1})(\mu)\defined U_t(\bar\pi_{t-1}(\mu))(\mu),\qquad\mu\in\aleph(\F_t);
$$
in particular, $\tilde W_0=U_0$ and $\tilde W_{T+1}(\pi)=Y_\pi$, $\pi\in\Pi$.
We prove by induction that, for each $0\leq t\leq T+1$ and $\bar\pi_{t-1}\in\bar\Pi_{t-1}$,
\begin{equation}\label{eq:wu}
\text{$\tilde W_t(\bar\pi_{t-1}) \in L^p(\F_t)$ and belongs to the class $W_t(\bar\pi_{t-1})$,}
\end{equation}
and, for each $0\leq t\leq T$ and $\bar\pi_{t-1}\in\bar\Pi_{t-1}$,
\begin{equation}\label{eq:pio}
\text{$x_t(\bar\pi_{t-1})$ is a.s.\ optimal in (\ref{eq:na}) parametrized by $\bar\pi_{t-1}$.}
\end{equation}
For $t=T+1$, (\ref{eq:wu}) holds as $\tilde W_{T+1}(\pi)=Y_\pi=W_{T+1}(\pi)$.

Now let $0\leq t\leq T$ and assume (\ref{eq:wu}) to hold for $t+1$ in place of $t$. Fix $\bar\pi_{t-1}\in\bar\Pi_{t-1}$, $\bar\pi_t\in\Pi_t(\bar\pi_{t-1})$ and $\mu\in\aleph(\F_t)$. As $\bar\pi_t$ is $\F_t$-measurable, $\bar\pi_t(\nu)=\bar\pi_t(\mu)$ for each atom $\nu\subseteq\mu$ of $\F_{t+1}$, so $\tilde W_{t+1}(\bar\pi_t)=U_{t+1}(\bar\pi_t(\mu))$ on $\mu$, where $\tilde W_{t+1}(\bar\pi_t)\in\L^p(\F_{t+1})$ by the induction assumption. Hence, by the definition of $\hat\varrho_t(U_{t+1}(\bar\pi_t(\mu)))(\mu)$, and as $\pi_t(\mu)\in A_t(\bar\pi_{t-1}(\mu),\mu)$,
\begin{equation}\label{eq:wge}
\hat\varrho_t(\tilde W_{t+1}(\bar\pi_t))(\mu)=\hat\varrho_t(U_{t+1}(\bar\pi_t(\mu)))(\mu)\geq U_t(\bar\pi_{t-1}(\mu))(\mu)=\tilde W_t(\bar\pi_{t-1})(\mu),\qquad\mu\in\aleph(\F_t),
\end{equation}
with equality for $\bar\pi_t=x_t(\bar\pi_{t-1})$ by the optimality of $\alpha_t$. In particular, $\tilde W_t(\bar\pi_{t-1})=\hat\varrho_t(\tilde W_{t+1}(x_t(\bar\pi_{t-1})))$ is $\F_t$-measurable and belongs to $L^p(\F_t)$. As $\hat\varrho_t(\tilde W_{t+1}(\bar\pi_t))$ belongs to the class $\varrho_t(\tilde W_{t+1}(\bar\pi_t))=\varrho_t(W_{t+1}(\bar\pi_t))$ by the induction assumption, (\ref{eq:wge}) gives
$$
\varrho_t(W_{t+1}(\bar\pi_t))\geq\tilde W_t(\bar\pi_{t-1})\quad\text{a.s.},\qquad\bar\pi_t\in\Pi_t(\bar\pi_{t-1}),
$$
with equality for $\bar\pi_t=x_t(\bar\pi_{t-1})$. Hence, by the definition of the essential infimum, $W_t(\bar\pi_{t-1})=\tilde W_t(\bar\pi_{t-1})$ a.s., which is (\ref{eq:wu}), and (\ref{eq:pio}) holds.

As (\ref{eq:pio}) holds for every $t$ and $(\varrho_t)$ are monotone, the assumptions of Theorem~\ref{thm:nn} are fulfilled.

Ad (i) and (ii): As $U_0=\tilde W_0=W_0$ by (\ref{eq:wu}), (i) follows from (i) of Theorem~\ref{thm:nn}, and (ii) follows from (ii) of Theorem~\ref{thm:nn}, as $\xi=\hat x$.

\noindent Ad (iii): Let $\pi\in\Pi$ be optimal in (\ref{eq:nn}) and fix $0\leq t\leq T$. By Theorem~\ref{thm:nn}~(iii) and (\ref{eq:wu}), $\hat\varrho_t(\tilde W_{t+1}(\bar\pi_t))=\varrho_t(W_{t+1}(\bar\pi_t))=W_t(\bar\pi_{t-1})=\tilde W_t(\bar\pi_{t-1})$ a.s. As $\hat\varrho_t(\tilde W_{t+1}(\bar\pi_t))$ and $\tilde W_t(\bar\pi_{t-1})$ are $\F_t$-measurable, the set $N_t$ where they differ belongs to $\F_t$, and $\P(N_t)=0$. For each atom $\mu$ of $\F_t$ with $\mu\cap N_t=\emptyset$, (\ref{eq:wge}) thus holds with equality, i.e., $\hat\varrho_t(U_{t+1}(\bar\pi_t(\mu)))(\mu)=U_t(\bar\pi_{t-1}(\mu))(\mu)$, which means that $\pi_t(\mu)$ is optimal in (\ref{eq:sd}) parametrized by $\bar\pi_{t-1}(\mu)$ and $\mu$.
\end{proof}

\begin{remark}\label{rem:measopt}
The measurability assumption of Theorem~\ref{thm:strong} says that inserting an $\F_{t-1}$-measurable history into $\alpha_t$ gives an $\F_t$-measurable decision; \cite[Section~3.2]{Shapiro2017} avoids such ``delicate'' questions by assuming $\Omega$ finite. The assumption holds, e.g., in the following cases.

(a) $(\bar a_{t-1},\omega)\mapsto\alpha_t(\bar a_{t-1},\mu_t(\omega))$ is measurable with respect to $\B(\A)^{\otimes t}\otimes\F_t$ restricted to $\{(\bar a_{t-1},\omega):\bar a_{t-1}\in\bar A_{t-1}(\mu_t(\omega))\}$, where it is defined: inserting an $\F_{t-1}$-measurable history then gives a composition of measurable mappings, hence an $\F_t$-measurable decision.

(b) $\F_t$ is generated by a countable partition, e.g., if $\Omega$ is finite or if (\ref{eq:smeas}) holds with $S$ taking countably many values, as in Markov decision processes with countable state spaces \citep{Puterman1994}: then every function constant on the atoms of $\F_t$ is $\F_t$-measurable. In SP, this constancy is often imposed explicitly by nonanticipativity constraints.

(c) $\A=\R^n$ and the function minimized in (\ref{eq:sd}), set to $+\infty$ outside $A_t(\bar a_{t-1},\mu_t(\omega))$, is random lower semicontinuous in $a_t$ with parameter $(\bar a_{t-1},\omega)$ and the $\sigma$-algebra of (a): then the minimizers, which exist by assumption, can be selected measurably \citep[Theorems~7.39 and~7.42]{SDR}; by Lemma~\ref{rem:meas}~(ii), such a selection is of the form $\alpha_t(\bar a_{t-1},\mu_t(\omega))$, and (a) applies.

(d) If the problem is convex and risk neutral, i.e., $\A=\R^n$, $\varrho_t=\E(\bullet|\F_t)$, the loss is convex in the decisions and the constraints define convex sets, then, under mild additional conditions, measurable solutions of the Bellman equations exist, see \cite[Theorem~2.2 and Corollary~1.34]{PennanenPerkkio2024}.

Conditions (a)–(d) apply equally to the measurability assumption on $\beta_t$ in Theorem~\ref{thm:eopt}.
\end{remark}

\begin{remark}\label{rem:markov}
Often, the strong DPEs need to be evaluated only at the possible values of $S_t$ rather than at all atoms of $\F_t$: if (\ref{eq:smeas}) holds with a Markov $S$, the loss depends on chance only through $S_T$, the sets $A_t(\bar a_{t-1},\mu)$ depend on $\mu$ only through $S_t(\mu)$ and each $\varrho_t$ is law invariant with $\Phi_t(\omega,\bullet)$ depending on $\omega$ only through $S_t(\omega)$, then (with suitably chosen versions) the conditional distributions entering (\ref{eq:sd}) depend on the atom $\mu$ only through $S_t(\mu)$, and so do $U_t(\bar a_{t-1})(\mu)$ and the optimal decisions.
\end{remark}

\subsection{Unsolved DPEs}

This subsection deals with the case when no solutions of the DPEs, weak or strong, are available. By Theorem~\ref{thm:unsolved} below, given locality and upper continuity of the step criteria and a lower bound on the loss, the weak DPEs still hold, i.e., $W_0=V$. By Theorem~\ref{thm:eopt} below, if the step criteria are translation invariant and pointwise local and $\epsilon$-optimal solutions of the step problems exist, they constitute a $(T+1)\epsilon$-optimal solution of the original problem.

\begin{theorem}\label{thm:unsolved}
Let each $\varrho_t$, $0 \leq t \leq T$, be local and upper continuous. Let $\Pi \neq \emptyset$ and let there exist $\underline Y \in L^p(\F)$ such that $\underline Y \leq Y_\pi$ a.s.\ for each $\pi \in \Pi$. Then $-\infty < W_0 = V < \infty$.
\end{theorem}

\begin{proof}
We prove $V_0 = W_0$, where $V_\bullet$ is defined by (\ref{eq:vdef}); recall that, by definition, $V_0 = V$. We proceed by backward induction, proving that
\begin{equation}
V_{t+1}(\bar \pi_{t}) \in L^p(\F_{t+1}),\qquad \bar \pi_{t} \in \bar \Pi_{t},
\label{eq:laia}
\end{equation}
\begin{equation}
V_{t}(\bar \pi_{t-1})=W_{t}(\bar \pi_{t-1}) \quad \text{a.s.},\qquad \bar \pi_{t-1} \in \bar \Pi_{t-1},
\label{eq:yaia}
\end{equation}
for $0\leq t<T$ and $0\leq t\leq T$, respectively.
As the definitions of $V_T$ and $W_T$ coincide, (\ref{eq:yaia}) holds for $t=T$.

Now let $0 \leq t < T$ and assume (\ref{eq:yaia}) to hold with $t+1$ in place of $t$.
Fix $\bar \pi_{t} \in \bar \Pi_{t}$. By the definition of $\bar \Pi_t$, there exists at least one $\varpi \in P_{t+1}(\bar \pi_{t})$; hence $V_{t+1}(\bar \pi_{t}) < \infty$ a.s.
By Lemmas~\ref{lem:dw} and~\ref{lem:dds} (see Appendix~\ref{sec:aux}), there exist $\varpi_n \in P_{t+1}(\bar \pi_t)$, $n \in \N$, such that $\rho_{t+1}(Y_{\varpi_n}) \downarrow V_{t+1}(\bar \pi_{t})$ a.s. As $\rho_{t+1}(\underline Y) \leq V_{t+1}(\bar \pi_t) \leq \rho_{t+1}(Y_{\varpi_1})$ a.s., we have (\ref{eq:laia}).
Further, by the upper continuity and monotonicity of $\varrho_t$,
$$\underbrace{\rho_{t}(Y_{\varpi_n})}_{=\varrho_t(\rho_{t+1}(Y_{\varpi_n}))} \downarrow \varrho_t(V_{t+1}(\bar \pi_t))\quad\text{a.s.}$$
Since, on the other hand, by the definition of $V_{t+1}$ and monotonicity,
for any $\varpi \in P_{t+1}(\bar \pi_t)$, $$\underbrace{\rho_t(Y_{\varpi})}_{=\varrho_t(\rho_{t+1}(Y_\varpi))} \geq \varrho_t(V_{t+1}(\bar \pi_t))\quad \text{a.s.},$$
we have
\begin{equation}
 \varrho_t(V_{t+1}(\bar \pi_t))
 =
\essinf_{\varpi \in P_{t+1}(\bar \pi_{t})} \rho_t(Y_\varpi), \qquad \bar \pi_{t} \in \bar \Pi_t.
\label{eq:ess}
\end{equation}
Now fix $\bar \pi_{t-1} \in \bar \Pi_{t-1}$. Using Lemma~\ref{lem:lb} (note that $P_t(\bar\pi_{t-1})=\bigcup_{\bar\pi_t\in\Pi_t(\bar\pi_{t-1})}P_{t+1}(\bar\pi_t)$), (\ref{eq:ess}), the induction assumption together with (\ref{eq:laia}) and Lemma~\ref{lem:aseq}, and the definition (\ref{eq:na}), we get
$$
V_t(\bar \pi_{t-1}) =
 \essinf_{\bar \pi_{t} \in \Pi_{t}(\bar \pi_{t-1})}\left(\essinf_{\varpi \in P_{t+1}(\bar \pi_{t})} \rho_t(Y_\varpi) \right)
=  \essinf_{\bar \pi_{t} \in \Pi_{t}(\bar \pi_{t-1})} \varrho_t(V_{t+1}(\bar \pi_t))
= \essinf_{\bar \pi_{t} \in \Pi_{t}(\bar \pi_{t-1})} \varrho_t(W_{t+1}(\bar \pi_t))
=W_{t}(\bar \pi_{t-1}) \quad \text{a.s.}
$$

By induction, (\ref{eq:yaia}) holds for $t=0$, i.e., $W_0=V_0=V$. Finally, by the monotonicity of $\rho$, $-\infty<\rho(\underline Y)\leq V\leq\rho(Y_\pi)<\infty$ for any $\pi\in\Pi$.
\end{proof}

\begin{theorem}\label{thm:eopt}
Let each $\varrho_t$, $0\leq t\leq T$, be translation invariant, let $\hat\varrho_t$ be a pointwise local version of $\varrho_t$, and let $\epsilon>0$. Put $\tilde U_{T+1}(\bar a_T)(\omega)\defined y(\bar a_T,\omega)$, $\omega\in\Omega$, $\bar a_T\in\bar A_T(\{\omega\})$. Recursively for $t=T,T-1,\dots,0$, assume that, for each $\mu\in\aleph(\F_t)$ and $\bar a_{t-1}\in\bar A_{t-1}(\mu)$, $\tilde U_{t+1}((\bar a_{t-1},a_t))$ coincides on $\mu$ with an element of $\L^p(\F_{t+1})$ for each $a_t\in A_t(\bar a_{t-1},\mu)$ (cf.\ Remark~\ref{rem:sdwd}) and that there exists an $\epsilon$-optimal solution $\beta_t(\bar a_{t-1},\mu)$ of
\begin{equation}\label{eq:eproblem}
Q_t(\bar a_{t-1})(\mu)\defined\inf_{a_t\in A_t(\bar a_{t-1},\mu)}\hat\varrho_t(\tilde U_{t+1}((\bar a_{t-1},a_t)))(\mu),
\end{equation}
i.e., $\beta_t(\bar a_{t-1},\mu)\in A_t(\bar a_{t-1},\mu)$ and $\tilde U_t(\bar a_{t-1})(\mu)\leq Q_t(\bar a_{t-1})(\mu)+\epsilon$, where
\[
\tilde U_t(\bar a_{t-1})(\mu)\defined\hat\varrho_t\bigl(\tilde U_{t+1}((\bar a_{t-1},\beta_t(\bar a_{t-1},\mu)))\bigr)(\mu).
\]
Finally, assume that, for each $1\leq t\leq T$, $\omega\mapsto\beta_t(\varpi(\omega),\mu_t(\omega))$ is $\F_t$-measurable whenever the history $\varpi$ is an $\F_{t-1}$-measurable random vector with $\varpi(\omega)\in\bar A_{t-1}(\mu_t(\omega))$, $\omega\in\Omega$. Then the policy $\zeta=(\zeta_0,\dots,\zeta_T)$ given recursively by $\zeta_t(\mu)\defined\beta_t(\bar\zeta_{t-1}(\mu),\mu)$, $\mu\in\aleph(\F_t)$, $0\leq t\leq T$, where $\bar\zeta_{-1}\defined()$, belongs to $\Pi$ and is $(T+1)\epsilon$-optimal in (\ref{eq:nn}), i.e., $-\infty<V\leq\rho(Y_\zeta)\leq V+(T+1)\epsilon$.
\end{theorem}

\begin{proof}
For $0\leq t\leq T$ and each $\F_{t-1}$-measurable $\varpi$ with $\varpi(\mu)\in\bar A_{t-1}(\mu)$, $\mu\in\aleph(\F_t)$ (for $t=0$, $\varpi=()$), put
$$
\tilde x_t(\varpi)(\mu)\defined(\varpi(\mu),\beta_t(\varpi(\mu),\mu)),\qquad\mu\in\aleph(\F_t).
$$
Exactly as in the proof of Theorem~\ref{thm:strong} (with $\beta_t$ in place of $\alpha_t$), $\tilde x_t(\bar\pi_{t-1})\in\Pi_t(\bar\pi_{t-1})$ for each $\bar\pi_{t-1}\in\bar\Pi_{t-1}$, and $\bar\zeta_t=\tilde x_t(\bar\zeta_{t-1})\in\bar\Pi_t$, $0\leq t\leq T$; in particular, $\zeta\in\Pi$. 

For $0 \leq t \leq T+1$ and $\bar \pi_{t-1} \in \bar \Pi_{t-1}$, put
$$
\tilde Z_t(\bar \pi_{t-1})(\mu)\defined \tilde U_t(\bar \pi_{t-1}(\mu))(\mu),\qquad\mu\in\aleph(\F_t)
$$
(so $\tilde Z_{T+1}(\pi)=Y_\pi$ and $\tilde Z_0=\tilde U_0$). By the definition of $\tilde U_t$ and pointwise locality, we have, for each $0 \leq t \leq T$ and $\bar \pi_{t-1} \in \bar \Pi_{t-1}$,
$$
\tilde Z_t(\bar\pi_{t-1})(\mu) =\hat\varrho_t(\tilde U_{t+1}(\tilde x_t(\bar\pi_{t-1})(\mu)))(\mu)=
\hat\varrho_t(\tilde Z_{t+1}(\tilde x_t(\bar\pi_{t-1})))(\mu),\qquad \mu \in \aleph(\F_t),$$
provided that $\tilde Z_{t+1}(\tilde x_t(\bar\pi_{t-1})) \in \L^p(\F_{t+1})$; thus we immediately get, by backward induction, that, for any $0\leq t \leq T$ and
$\bar\pi_{t-1}\in\bar\Pi_{t-1}$
\begin{equation}
\tilde Z_t(\bar \pi_{t-1}) \in \L^p(\F_t), 
\label{eq:znes}
\end{equation}
and, taking $\rho_{T+1}(Y)\defined Y$,
\begin{equation}
\tilde Z_t(\bar \pi_{t-1}) = \rho_t(Y_{\tilde x_T(\dots (\tilde x_{t}(\bar \pi_{t-1})) \dots )})\quad\text{a.s.}
\label{eq:zrho}
\end{equation}
in particular, 
\begin{equation}\label{eq:tz0r}
\tilde Z_0=\rho(Y_\zeta).
\end{equation}

Now let $0\leq t \leq T$, $\bar\pi_{t-1}\in\bar\Pi_{t-1}$ and $\bar\pi_t\in\Pi_t(\bar\pi_{t-1})$. As $\bar\pi_t$ is constant on each $\mu\in\aleph(\F_t)$, $\tilde Z_{t+1}(\bar\pi_t)=\tilde U_{t+1}(\bar\pi_t(\mu))$ on $\mu$; hence, the pointwise locality of $\hat\varrho_t$, the feasibility of $\pi_t(\mu)$ in (\ref{eq:eproblem}) and the $\epsilon$-optimality of $\beta_t$ give
\begin{equation}\label{eq:zge}
\hat\varrho_t(\tilde Z_{t+1}(\bar\pi_t))(\mu)=\hat\varrho_t(\tilde U_{t+1}(\bar\pi_t(\mu)))(\mu)\geq Q_t(\bar\pi_{t-1}(\mu))(\mu)\geq\tilde Z_t(\bar\pi_{t-1})(\mu)-\epsilon,\qquad\mu\in\aleph(\F_t).
\end{equation}

Next we prove by backward induction that, for each $0\leq t\leq T+1$ and $\pi\in\Pi$ (with $\rho_{T+1}(Y)\defined Y$),
\begin{equation}
\tilde Z_t(\bar\pi_{t-1})\leq\rho_t(Y_\pi)+(T-t+1)\epsilon\quad\text{a.s.}
\label{eq:epsopt}
\end{equation}
For $t=T+1$, (\ref{eq:epsopt}) holds with equality. Let $0\leq t\leq T$, assume (\ref{eq:epsopt}) for $t+1$ in place of $t$, and let $\pi\in\Pi$. By (\ref{eq:zge}), the induction assumption and the monotonicity and translation invariance of $\varrho_t$,
$$
\tilde Z_t(\bar\pi_{t-1})-\epsilon\leq\varrho_t(\tilde Z_{t+1}(\bar\pi_t))\leq\varrho_t\bigl(\rho_{t+1}(Y_\pi)+(T-t)\epsilon\bigr)=\rho_t(Y_\pi)+(T-t)\epsilon\quad\text{a.s.},
$$
which is (\ref{eq:epsopt}). For $t=0$, (\ref{eq:epsopt}) gives, together with (\ref{eq:tz0r}), that $\rho(Y_\zeta)=\tilde Z_0\leq\rho(Y_\pi)+(T+1)\epsilon$ for each $\pi\in\Pi$, i.e., $\rho(Y_\zeta)\leq V+(T+1)\epsilon$, so $V>-\infty$; finally, $V\leq\rho(Y_\zeta)<\infty$ as $\zeta\in\Pi$.
\end{proof}

\section{Non-Local Decompositions and Augmentation}
\label{sec:nonlocal}

In this section, we discuss non-local decompositions of selected overall criteria, which have no monotone local decompositions, and the solution of problems (\ref{eq:nn}) with these criteria by means of augmentation, i.e., by adding an artificial decision variable.
There is only scarce literature on the former topic (\cite{PflugPichler2016} for $\cvar$ and \cite{Hau2023} for $\VaR$), to which we add some minor insights. Augmentation, on the other hand, is a well-known and frequently used technique; our results on it should not be regarded as novel, and we include them mainly to fit the topic into our framework.

Throughout this section, let $Y$ be a real random variable and, for any $\sigma$-algebra $\G\subseteq\F$, let $F(\bullet|\G)$ be its conditional distribution function given $\G$, defined before (\ref{eq:essvar}), with the convention $F(-\infty|\bullet)=0$, $F(+\infty|\bullet)=1$.

\subsection{Decomposition of $\cvar$}

In \cite[Lemma~22]{PflugPichler2016}, $\cvar$ is expressed by means of its conditional counterparts as follows: let $\H\subseteq\F$, $Y\in L^\infty(\F)$ and $0\leq\alpha\leq 1$. Then
\begin{equation}
\cvar_\alpha(Y)=\sup\Bigl\{\E\bigl(Z\,\cvar_{1-(1-\alpha)Z}(Y|\H)\bigr):\
Z\triangleleft\H,\ Z\geq0,\ \E Z=1,\ (1-\alpha)Z\leq1\Bigr\}.
\label{eq:ppmax}
\end{equation}

In the next proposition, in addition to applying the well-known Rockafellar--Uryasev formula \cite[Theorem~10]{RockafellarUryasev2002} in the conditional context, we identify a maximizer of (\ref{eq:ppmax}), which gives a non-local decomposition of conditional $\cvar$ with a $\G$-measurable level, valid not only in $L^\infty$ but also in $L^1$.

\begin{proposition}\label{prop:cvardec}
Let $\G\subseteq\H\subseteq\F$ be $\sigma$-algebras, $\alpha\triangleleft\G$, $0\leq\alpha\leq1$,
and $Y\in L^1(\F)$. Then, a.s.,
\begin{equation}
\cvar_\alpha(Y|\G)=
\begin{cases}
\E(Y|\G)=\E\bigl(\E(Y|\H)\bigm|\G\bigr)=\E\bigl(\cvar_0(Y|\H)\bigm|\G\bigr)
 & \textup{on }[\alpha=0],\\[1ex]
\displaystyle\min_u\Bigl[u+\frac{1}{1-\alpha}\E\bigl((Y-u)^+\bigm|\G\bigr)\Bigr]
=\E\bigl(Z\,\cvar_{A}(Y|\H)\bigm|\G\bigr)
 & \textup{on }[0<\alpha<1],\\[1ex]
\esssup(Y|\G)=\esssup\bigl(\esssup(Y|\H)\bigm|\G\bigr)=\esssup\bigl(\cvar_1(Y|\H)\bigm|\G\bigr)
 & \textup{on }[\alpha=1],
\end{cases}
\label{eq:ccvec}
\end{equation}
with
\[
Z\defined\frac{1-A}{1-\alpha},\qquad
A\defined(1-\theta)F(U^-|\H)+\theta F(U|\H),\qquad 
U\defined\VaR_\alpha(Y|\G),
\]
\[
\theta\defined
\begin{cases}
\dfrac{\alpha-F(U^-|\G)}{F(U|\G)-F(U^-|\G)} & \textup{on }[F(U^-|\G)<F(U|\G)],\\[2mm]
1 & \textup{otherwise},
\end{cases}
\]
the minimum in (\ref{eq:ccvec}) being taken over $\G$-measurable $u$ and attained at $u=U$.
\end{proposition}

\begin{remark}
For trivial $\G$, constant $0<\alpha<1$ and $Y\in L^\infty(\F)$, the supremum in (\ref{eq:ppmax}) is attained at $Z=(1-A)/(1-\alpha)$: this $Z$ is feasible, as $0\leq A\leq1$ and $\E Z=1$, the level of the conditional $\cvar$ is 
$1-(1-\alpha)Z=A$, and it attains $\cvar_\alpha(Y)$ by (\ref{eq:ccvec}).
\end{remark}

\begin{proof}[Proof of the proposition]
On $[\alpha=0]$, $\cvar_\alpha(Y|\G)=\E(Y|\G)$, so the first branch follows by the tower
property.

On $[\alpha=1]$, the first equality is the definition of $\cvar_1(\bullet|\G)$, the second one
is the tower property of the conditional essential supremum,
Lemma~\ref{lem:esssup}~(ii), and the last one is the definition of $\cvar_1(\bullet|\H)$.

On $[0<\alpha<1]$, the first equality follows from
\cite[Theorem~10]{RockafellarUryasev2002}, applied to the conditional distribution function
$F(\bullet|\G)$ (note that $\E((Y-u)^+|\G)=\int(y-u)^+\,\dw F(y|\G)$ a.s.\ for $\G$-measurable $u$). 
Before proving the remaining equalities, note that $U\in\R$ on this set. Also note
that $\E(Z|\G)=1$, i.e., $\E(A|\G)=\alpha$. Indeed, since $\theta$ and $U$ are
$\G$-measurable and $\G\subseteq\H$, $\E(A|\G)=(1-\theta)F(U^-|\G)+\theta F(U|\G)$ by
the tower property. On $[F(U^-|\G)<F(U|\G)]$, the right-hand side equals $\alpha$ by the
definition of $\theta$; on $[F(U^-|\G)=F(U|\G)]$, we have $\theta=1$ and the
right-hand side equals $F(U|\G)$, which is $\alpha$ because
$F(U^-|\G)\leq\alpha\leq F(U|\G)$, $U$ being the conditional $\alpha$-quantile.

Now, as $U$ is a minimizer in the first expression \cite[Theorem~10]{RockafellarUryasev2002},
integrating by parts, we get
\begin{multline*}
\cvar_\alpha(Y|\G)=U+\frac{1}{1-\alpha}\int_U^\infty[1-F(x|\G)]\,\dw x
=\E(Z|\G) U+\frac{1}{1-\alpha}\int_U^\infty\E\bigl(1-F(x|\H)\bigm|\G\bigr)\,\dw x\\
=\E\Bigl(ZU+\frac{1}{1-\alpha}\int_U^\infty[1-F(x|\H)]\,\dw x\Bigm|\G\Bigr)
=\E\bigl(Z\,\cvar_{A}(Y|\H)\bigm|\G\bigr).
\end{multline*}
The third equality interchanges the integral and the conditional
expectation.\footnote{Put $I_{\mathcal K}\defined\int_U^\infty[1-F(x|\mathcal K)]\,\dw x$ for
$\mathcal K=\G$ as well as for $\mathcal K=\H$. With the version $1-F(x|\G)$ of
$\E(1-F(x|\H)|\G)$ used in the second equality, the interchange means that
$\E(I_\H|\G)=I_\G$ a.s. Now, integrating by parts as in the first equality,
$I_{\mathcal K}=\int_\R(y-U)^+\,\dw F(y|\mathcal K)$ a.s.\ (the boundary term vanishes a.s.,
as $Y\in L^1$), and this equals $\E((Y-U)^+|\mathcal K)$ a.s.\
by the disintegration theorem \cite[Theorem~6.4]{Kallenberg02}, $U$ being $\G$-, hence
$\mathcal K$-measurable. Thus,
$\E(I_\H|\G)=\E\bigl(\E((Y-U)^+|\H)\bigm|\G\bigr)=\E((Y-U)^+|\G)=I_\G$ a.s.\ by the tower
property.}
For the last equality, it suffices to show
\begin{equation}
Z\,\cvar_{A}(Y|\H)=ZU+\frac{1}{1-\alpha}\int_U^\infty[1-F(x|\H)]\,\dw x.
\label{eq:zcvar}
\end{equation}
As $0\leq\theta\leq1$, we have $F(U^-|\H)\leq A\leq F(U|\H)$, hence
\begin{equation}
U \in [\VaR_{A}(Y|\H),\VaR^+_{A}(Y|\H)],\qquad \VaR^+_{A}(Y|\H)\defined\inf\bigl\{x\in\R:F(x|\H)>A\bigr\},
\label{eq:varvar}
\end{equation}
where, on $[0<A<1]$, the interval is exactly the set of minimizers in
\[
\cvar_{A}(Y|\H)=\min_v\Bigl[v+\frac{1}{1-A}\int_v^\infty[1-F(x|\H)]\,\dw x\Bigr]
\]
by \cite[Theorem~10]{RockafellarUryasev2002}; multiplying by
$Z=(1-A)/(1-\alpha)$ gives (\ref{eq:zcvar}). 

On $[A=0]$, 
$F(U^-|\H)=0$, i.e., $Y\geq U$ a.s.\ given $\H$, so
$U+\int_U^\infty[1-F(x|\H)]\,\dw x=U+\int_U^\infty[x-U]\,\dw F(x|\H)=\E(Y|\H)=\cvar_0(Y|\H)$. Multiplying by $Z=1/(1-\alpha)$ we get (\ref{eq:zcvar}).

 On
$[A=1]$, $F(U|\H)=1$, so the integral vanishes, $Z=0$ and
$\cvar_1(Y|\H)=\esssup(Y|\H)\leq U<\infty$, so both sides of (\ref{eq:zcvar}) are zero.
\end{proof}

It should be noted that our decomposition is of little practical use in optimization, 
as it requires the (conditional) $\VaR$ of the loss, which depends on the policy and is thus unknown before the problem is solved. Even using the original decomposition (\ref{eq:ppmax}), which does not require this knowledge, is not very helpful in practical optimization, as it involves maximization while the overall problem is a minimization \citep{Hau2023}. On the other hand, our decomposition illustrates that a $\cvar$-optimal decision maker takes less risk after favorable developments, i.e., when wealthier. Indeed, given $\H$ (e.g.\ $\H=\F_{t+1}$), the level $A\in[F(U^-|\H),F(U|\H)]$ is high, making $\cvar_A(Y|\H)$ more risk averse, if the loss is likely to stay below $U$, and low, making it closer to $\E(Y|\H)$, otherwise.
Fortunately, the Rockafellar--Uryasev formula (the first equality in the second branch of (\ref{eq:ccvec})) 
optimizes in the same direction, so it may be combined with the original problem. 
Moreover, it extends to $\MCV$, defined by (\ref{eq:mcvdef}), in a straightforward and well-known way; see, e.g.,
\cite[(4.8)]{Shapiro2011} or, in the conditional form, \cite[(5.418)]{SDR}.

\begin{corollary}\label{cor:mcvru}
Let $\G\subseteq\F$ be a $\sigma$-algebra, $\alpha,\lambda\triangleleft\G$, $0<\alpha<1$,
$0\leq\lambda\leq1$, and $Y\in L^1(\F)$. Then
\begin{equation}
\MCV_{\alpha,\lambda}(Y|\G)
=\min_u\Bigl[u+\E\bigl(\kappa_{\alpha,\lambda}(Y-u)\bigm|\G\bigr)\Bigr],
\qquad
\kappa_{\alpha,\lambda}(x)\defined
\begin{cases}
(1-\lambda)\,x, & x\leq0,\\[1mm]
\Bigl(1-\lambda+\dfrac{\lambda}{1-\alpha}\Bigr)x, & x>0,
\end{cases}
\label{eq:mcvru}
\end{equation}
the minimum being taken over $\G$-measurable $u$ and attained at $u=\VaR_\alpha(Y|\G)$ (the conditional expectation exists a.s., as $\E(|Y-u|\,|\G)\leq\E(|Y|\,|\G)+|u|<\infty$ a.s.).
\end{corollary}

\begin{proof}
As $\kappa_{\alpha,\lambda}(x)=(1-\lambda)x+\frac{\lambda}{1-\alpha}x^+$ and $\alpha$ and
$\lambda$ are $\G$-measurable, we have, for any $\G$-measurable $u$,
$
u+\E\bigl(\kappa_{\alpha,\lambda}(Y-u)\bigm|\G\bigr)
=(1-\lambda)\E(Y|\G)
+\lambda\Bigl[u+\frac{1}{1-\alpha}\E\bigl((Y-u)^+\bigm|\G\bigr)\Bigr].
$
As $\lambda\geq0$, the assertion follows from the first equality in the second branch of
(\ref{eq:ccvec}), $\VaR_\alpha(Y|\G)$ being a minimizer there (see the proof of
Proposition~\ref{prop:cvardec}).
\end{proof}

\begin{corollary}\label{cor:cvaraug}
Let $0<\alpha<1$ and $0\leq\lambda\leq1$ be constants, let $\rho=\MCV_{\alpha,\lambda}$ and let
$Y_\pi\in L^1(\F)$ for each $\pi\in\Pi$. For $u\in\R$, put
\[
\tilde y\bigl((u,a_0),a_1,\dots,a_T,\omega\bigr)\defined
u+\kappa_{\alpha,\lambda}\bigl(y(a_0,\dots,a_T,\omega)-u\bigr),
\qquad
Y^u_\pi\defined u+\kappa_{\alpha,\lambda}(Y_\pi-u),\quad\pi\in\Pi,
\]
and consider the augmented problem
\begin{equation}
V^a\defined\inf_{u\in\R,\ \pi\in\Pi}\E\,Y^u_\pi.
\label{eq:cvaraug}
\end{equation}
Then, $V$ being the optimal value of (\ref{eq:nn}),

(i) $V^a=V$,

(ii) if $(u^\star,\pi^\star)$ is optimal in (\ref{eq:cvaraug}), then $\pi^\star$ is optimal in
(\ref{eq:nn}),

(iii) if $\A$ is a convex subset of a linear space and $y(\bullet,\omega)$ is convex for each
$\omega\in\Omega$, then $$(u,a)\mapsto\tilde y((u,a_0),a_1,\dots,a_T,\omega)$$ is convex for each
$\omega\in\Omega$; consequently, for each $0\leq t\leq T$,
$(u,\pi)\mapsto\E\bigl(Y^u_\pi\bigm|\F_t\bigr)$ is convex (a.s.) on each convex subset of
$\R\times\Pi$.
\end{corollary}

\begin{proof}
By Corollary~\ref{cor:mcvru} with trivial $\G$, $\MCV_{\alpha,\lambda}(Y_\pi)=\min_u\E\,Y^u_\pi$
for each $\pi\in\Pi$; taking the infimum over $\pi$ gives (i).

\noindent (ii) By (i),
$V=\E\,Y^{u^\star}_{\pi^\star}\geq\MCV_{\alpha,\lambda}(Y_{\pi^\star})\geq V$.

\noindent (iii) As
$\kappa_{\alpha,\lambda}$ is convex and nondecreasing, its slopes being
$0\leq1-\lambda\leq1-\lambda+\lambda/(1-\alpha)$, its composition with the convex function
$(u,a)\mapsto y(a,\omega)-u$ is convex, and so is the sum with $u$. As
$|\kappa_{\alpha,\lambda}(x)|\leq|x|/(1-\alpha)$, $Y^u_\pi$ is integrable, and the convexity of
$\E(Y^u_\pi|\F_t)$ follows by the monotonicity and linearity of $\E(\bullet|\F_t)$.
\end{proof}

\begin{remark}
Items (ii) and (iii) of Corollary~\ref{cor:cvaraug} allow the use of standard solution techniques for problems with a convex loss $y$ and $\rho=\MCV_{\alpha,\lambda}$. Moreover, if $y$ and the constraint functions $g_t$ are affine in the actions and the random parameters take finitely many values, linear solvers can be used: as $\tilde y=(1-\lambda)y+\lambda u+\frac{\lambda}{1-\alpha}(y-u)^+$, the piecewise linear term $(y-u)^+$ may be replaced by an auxiliary variable $s$ subject to $s\geq y-u$ and $s\geq0$, which does not change the optimal value, the coefficient $\frac{\lambda}{1-\alpha}$ being nonnegative. In particular, if the corresponding risk-neutral problem is amenable to SDDP (i.e., linear, with ties only between consecutive stages, with stage-wise independent random parameters taking finitely many values at each stage), the same technique may be used at the price of adding to the state of each stage the variable $u$, free at the first stage and copied at each subsequent one, and, unless $y$ depends on the final state only, the accumulated loss ($s$ being a variable of the last stage).
\end{remark}

\subsection{Decomposition of $\VaR$}

For a finite $\Omega$, \cite[Theorem~5.1]{Hau2023} decompose
$\VaR$ by means of random levels; rewritten for losses, their decomposition reads
\begin{equation}
\VaR_\alpha(Y)=\inf\Bigl\{\esssup\VaR_Z(Y|\H):\ Z\triangleleft\H,\ 0\leq Z\leq1,\
\E Z\geq\alpha\Bigr\}.
\label{eq:hauinf}
\end{equation}
In contrast to (\ref{eq:ppmax}), the level is minimized here, i.e., in the same direction as in
the overall problem, which is why this decomposition yields dynamic programming equations
\cite[Theorem~5.2]{Hau2023}, cf.\ \cite{LiZhongBrandeau2022}.

In the next proposition, we extend (\ref{eq:hauinf}) to conditional $\VaR$ with a $\G$-measurable level on a general probability space, and we find its minimizer explicitly.

\begin{proposition}\label{prop:vardec}
Let $\G\subseteq\H\subseteq\F$ be $\sigma$-algebras, $\alpha\triangleleft\G$, $0\leq\alpha\leq1$,
and $Y\in L^0(\F)$. Then, a.s.,
\begin{multline}
\VaR_\alpha(Y|\G)
=\displaystyle\min_{Z\in\Zz_\alpha}\esssup\bigl(\VaR_Z(Y|\H)\bigm|\G\bigr)
\\
=
\esssup\bigl(\VaR_A(Y|\H)\bigm|\G\bigr)=
\begin{cases}
-\infty  & \textup{on }[\alpha=0],\\[1ex]
\min\bigl\{v:\ F(v|\G)\geq\alpha\bigr\}
 & \textup{on }[0<\alpha<1],\\
\esssup\bigl(\esssup(Y|\H)\bigm|\G\bigr)  & \textup{on }[\alpha=1],
\end{cases}
\label{eq:vardec}
\end{multline}
with
\[
A\defined F(\VaR_\alpha(Y|\G)|\H),\qquad
\Zz_\alpha\defined\bigl\{Z\triangleleft\H:\ 0\leq Z\leq1,\ \E(Z|\G)\geq\alpha\bigr\},
\]
the minima (on $[-\infty,\infty]$) being taken over $\G$-measurable $v$, resp.\ over $\Zz_\alpha$, and attained at
$v=\VaR_\alpha(Y|\G)$, resp.\ $Z=A$.
\end{proposition}

\begin{proof}
Put $U\defined\VaR_\alpha(Y|\G)$. We first show that the minimum over $\Zz_\alpha$ equals $U$ and
is attained at $Z=A$, i.e., the first two equalities in (\ref{eq:vardec}). For $Z\in\Zz_\alpha$,
put $Q_Z\defined\VaR_Z(Y|\H)$. As, in all three cases of its definition,
$\VaR_B(Y|\H)=\inf\{u\in\R:F(u|\H)\geq B\}$ (with $\inf\R=-\infty$ and $\inf\emptyset=\infty$),
we have, by the right-continuity of $F(\bullet|\H)$ and our convention $F(-\infty|\bullet)=0$,
$F(+\infty|\bullet)=1$, for each $\H$-measurable $[-\infty,\infty]$-valued $w$, pointwise on $\Omega$,
\begin{equation}
Q_Z\leq w\quad\Longleftrightarrow\quad F(w|\H) \geq Z.
\label{eq:geninv}
\end{equation}
Now, $A\in\Zz_\alpha$, as $\E(A|\G)=\E(F(U|\H)|\G)=F(U|\G)\geq\alpha$ by the tower property
and the right-continuity of $F(\bullet|\G)$ (trivially on $[U=\pm\infty]$),
and $Q_A\leq U$ by (\ref{eq:geninv}) with $w=U$, hence $\esssup(Q_A|\G)\leq U$ 
(recall that $\esssup(W|\G)$ is the smallest $\G$-measurable random variable dominating $W$ a.s., by Lemma~\ref{lem:esssup}~(i), which allows $W$ with values in $[-\infty,\infty]$, such as $Q_Z$, which is $-\infty$ on $[Z=0]$). It thus
suffices to show that $\esssup(Q_Z|\G)\geq U$ for each $Z\in\Zz_\alpha$. Suppose the contrary.
Then, for some $q\in\mathbb Q$ and $S\in\G$, $\P[S]>0$, we have $\esssup(Q_Z|\G)\leq q<U$,
hence $Q_Z\leq q$, on $S$, implying $Z\leq F(q|\H)$ on $S$ by (\ref{eq:geninv}).
 Taking conditional
expectations given $\G$, we get
\[
\alpha\leq\E(Z|\G)\leq\E\bigl(F(q|\H)\bigm|\G\bigr)=F(q|\G)<\alpha
\qquad\textup{on }S,
\]
the last inequality following from the definition of $U$, as $q<U$. This is impossible as
$\P[S]>0$.

It remains to show that $U$ equals the expression in the corresponding branch of
(\ref{eq:vardec}). On $[\alpha=0]$, $U=-\infty$ by definition; note that $A=F(-\infty|\H)=0$
there, i.e., the minimum is attained at the level $0$. On $[0<\alpha<1]$, $U\in\R$ and, by the
definition of $U$ and the right-continuity of $F(\bullet|\G)$, a $\G$-measurable $v$ fulfills
$F(v|\G)\geq\alpha$ if and only if $v\geq U$, so the minimum in the second branch is $U$,
attained at $v=U$. On $[\alpha=1]$, $U=\esssup(Y|\G)=\esssup(\esssup(Y|\H)|\G)$ by definition
and by the tower property, Lemma~\ref{lem:esssup}~(ii); note that each $Z\in\Zz_\alpha$ equals
$1$ a.s.\ there, as $1-Z\geq0$ and $\E(1-Z|\G)\leq1-\alpha=0$, so the minimum is taken over the
single level $1$.
\end{proof}

As already mentioned, unlike that of $\cvar$, the decomposition of $\VaR$ given by the first
equality in (\ref{eq:vardec}) can be incorporated into DPEs, with the level as an additional
state, since the level is minimized together with the policy. Moreover, similarly to $\cvar$,
the second branch of (\ref{eq:vardec}), i.e., the definition of the quantile, enables an
augmentation of problems with the criterion $\VaR_\alpha$, $0<\alpha<1$, the augmented variable
being the target $v$; for a fixed target, the resulting problem of minimizing the probability
of exceeding it was studied by \citet{WuLin1999} and \citet{XuMannor2011}. 
As for $\cvar$, the augmentation extends to the mean--$\VaR$ criterion $\MVaR_{\alpha,\lambda}$,
defined by (\ref{eq:mvarcond}) with trivial $\H$, which, for constants $0<\alpha<1$ and
$0\leq\lambda\leq1$, is finite for $Y\in L^1(\F)$ if $\lambda<1$ and for $Y\in L^0(\F)$ if
$\lambda=1$, in which case $(1-\lambda)\E Y\defined0$.

\begin{corollary}\label{cor:varaug}
Let $0<\alpha<1$ and $0<\lambda \leq 1$ be constants, let $\rho=\MVaR_{\alpha,\lambda}$ and, if
$\lambda<1$, let $Y_\pi\in L^1(\F)$ for each $\pi\in\Pi$. For $v\in\R$, put
\[
\tilde y\bigl((v,a_0),a_1,\dots,a_T,\omega\bigr)\defined
\charf_{(v,\infty)}\bigl(y(a_0,\dots,a_T,\omega)\bigr),
\qquad
Y^v_\pi\defined\charf_{[Y_\pi>v]},\quad\pi\in\Pi,
\]
and consider the augmented problem
\begin{equation}
V^a\defined\inf\bigl\{(1-\lambda)\E\,Y_\pi+\lambda v:\ v\in\R,\ \pi\in\Pi,\
\E\,Y^v_\pi\leq1-\alpha\bigr\}.
\label{eq:varaug}
\end{equation}
Then, $V$ being the optimal value of (\ref{eq:nn}),

(i) $V^a=V$,

(ii) if $(v^\star,\pi^\star)$ is optimal in (\ref{eq:varaug}), then $\pi^\star$ is optimal in
(\ref{eq:nn}) and $v^\star=\VaR_\alpha(Y_{\pi^\star})$,

(iii) $\psi(v)\defined\inf\bigl\{(1-\lambda)\E\,Y_\pi:\ \pi\in\Pi,\ \E\,Y^v_\pi\leq1-\alpha\bigr\}$,
with $\inf\emptyset\defined\infty$, is nonincreasing in $v$ and
$V=\inf_{v\in\R}\bigl[\lambda v+\psi(v)\bigr]$.

\end{corollary}

\begin{proof}
Let $\pi\in\Pi$ and $U_\pi\defined\VaR_\alpha(Y_\pi)\in\R$. As $\E\,Y^v_\pi=1-\P[Y_\pi\leq v]$, the
second branch of (\ref{eq:vardec}) with trivial $\G$ gives, for $v\in\R$,
\begin{equation}
\E\,Y^v_\pi\leq1-\alpha\quad\Longleftrightarrow\quad v\geq U_\pi.
\label{eq:varfeas}
\end{equation}
As $\lambda>0$, the minimum of $(1-\lambda)\E\,Y_\pi+\lambda v$ over the $v\in\R$ fulfilling
(\ref{eq:varfeas}) is thus $\MVaR_{\alpha,\lambda}(Y_\pi)$, attained only at $v=U_\pi$; taking the
infimum over $\pi$ gives (i). (ii) By (i),
$V=(1-\lambda)\E\,Y_{\pi^\star}+\lambda v^\star\geq\MVaR_{\alpha,\lambda}(Y_{\pi^\star})\geq V$, so
$\pi^\star$ is optimal and $v^\star$ is the minimizer $U_{\pi^\star}$. (iii) By (\ref{eq:varfeas}),
the set $\Pi_v\defined\{\pi\in\Pi:\E\,Y^v_\pi\leq1-\alpha\}=\{\pi\in\Pi:U_\pi\leq v\}$ is
nondecreasing in $v$, hence $\psi(v)=\inf_{\pi\in\Pi_v}(1-\lambda)\E\,Y_\pi$ is nonincreasing, and
splitting the infimum in (\ref{eq:varaug}) gives $V^a=\inf_{v\in\R}\bigl[\lambda v+\psi(v)\bigr]$,
which is $V$ by (i).
\end{proof}

\begin{remark}
By (iii), a problem with $\rho=\MVaR_{\alpha,\lambda}$ may be solved by a one-dimensional
search in the target $v$. For $\lambda=1$, i.e., $\rho=\VaR_\alpha$, the nonincreasing $\psi$ takes
only the values $0$ and $\infty$, so the search may be a bisection; for a fixed $v$,
$\psi(v)=0$ if and only if $\min_{\pi\in\Pi}\E\,Y^v_\pi\leq1-\alpha$, provided that the minimum
exists. This inner problem, i.e., the minimization of the probability of exceeding the target,
is problem (\ref{eq:nn}) with $\rho=\E$ and the loss $\tilde y$, so it may be solved by the strong DPEs of
Theorem~\ref{thm:strong} with $\varrho_t=\E(\bullet|\F_t)$, the value functions depending on $v$ as
on a parameter. For $\lambda<1$, $v\mapsto\lambda v+\psi(v)$ need not be monotone, and the inner
problem defining $\psi(v)$ is chance constrained; as its constraint $\E\,Y^v_\pi\leq1-\alpha$ is an
expectation constraint, it may be approached by the Lagrangian methods for constrained Markov
decision processes \citep[see, e.g.,][]{Altman1999}, which, however, need not be exact here. Indeed,
in both cases, unlike for $\MCV$, convexity is lost, $\tilde y$ being an indicator. Alternatively, for $\lambda=1$, by Proposition~\ref{prop:vardec}, the level
$Z$ may be carried as the state instead of the target, which leads to the dynamic programming
equations of \citet[Theorem~5.2]{Hau2023}.
\end{remark}

\section{Conclusions}

This paper has dealt with the solvability of sequential decision problems with general decision criteria. To some extent, it forms a self-contained whole: it identifies fairly general and weak conditions under which such problems can be solved by means of DPEs, namely the decomposability of the overall criterion into monotone step criteria which, for the DPEs in the usual (strong) sense, are in addition pointwise local. It also summarizes the ways of solving problems with the mean--$\VaR$ and mean--$\cvar$ criteria, which are widely used but, having no monotone local decompositions in general, cannot be solved by the DPEs directly. Moreover, the paper provides an overview of the decision criteria used in practice.

A natural and important subject of future research is the development of practical solution methods made possible by the present results, possibly including heuristics, which would be efficient in terms of both computation time and computer resources.

\section*{Use of AI Tools}

Generative AI tools were used in the preparation of this paper, namely ChatGPT
(GPT-5.5 Pro, OpenAI) and Claude (Claude Opus~5.5 and Claude Fable~5.2, Anthropic).
They were used for brainstorming, literature search, formalizing the language,
suggesting definitions, strengthened statements, proofs and counterexamples (including
their parameters), checking proofs and assumptions, checking the consistency of the
text, and final grammar editing.

Beyond routine checking and brainstorming, the AI tools contributed to the mathematical
content as follows; some of these contributions were made on their own initiative.
\begin{itemize}
\item \emph{Definitions.} The notion of pointwise locality (L$^\star$), Definition~\ref{def:pwloc},
was proposed in response to the impossibility of constructing the strong DPEs for step criteria
defined on equivalence classes of random variables. The AI also proposed a more suitable
definition of law invariance, Definition~\ref{def:i}, and strengthened an originally weaker version
of Definition~\ref{def:sdpe}, in which the sets $\bar A_t$ did not depend on the atom.
\item \emph{Statements.} The AI proposed a strengthening of an originally weaker version of
Proposition~\ref{prop:uniq}, together with its proof, and pointed out, unprompted, that
Theorem~\ref{thm:eopt}, unlike Theorem~\ref{thm:unsolved}, requires neither a lower bound on
the losses nor upper continuity of the step criteria.
\item \emph{Proofs.} The AI proposed the idea of the proof of Proposition~\ref{prop:lipwloc},
including the need for properness of the regular conditional probability
(Lemma~\ref{lem:proper}), the idea of the proof that every coherent mapping is upper continuous
(Proposition~\ref{prop:cohuc}), a direct proof, replacing a proof by contradiction, of the
monotonicity of the step mappings in Proposition~\ref{prop:tc}~(ii), and the proofs of the
auxiliary Lemmas~\ref{lem:dw}--\ref{lem:esssup} in Appendix~\ref{sec:aux}.
\item \emph{Counterexamples.} The AI proposed the counterexample of Remark~\ref{rem:cohnotli},
the parameters of the counterexample of Remark~\ref{rem:strictmon}, and the counterexample of
Appendix~\ref{sec:ce}.
\end{itemize}

All mathematical material proposed by the AI tools was checked by the author, and much of it
was rewritten to be readily understandable to a human reader. More generally, all output of
the AI tools was checked by the author, who takes full responsibility for the content of the paper.

\bibliographystyle{abbrvnat}  
\bibliography{cvar-url}

\appendix

\section{Auxiliary Results}
\label{sec:aux}

\begin{lemma} \label{lem:dw}
Let $1\leq t\leq T$, let $\varrho_t,\dots,\varrho_T$ be local and let $\bar\pi_{t-1}\in\bar\Pi_{t-1}$. Then, for any $\sigma,\varpi\in P_t(\bar\pi_{t-1})$, there exists $\varsigma\in P_t(\bar\pi_{t-1})$ such that $\rho_t(Y_\varsigma)=\rho_t(Y_\sigma)\wedge\rho_t(Y_\varpi)$ a.s.\ ($P_t$ are defined at (\ref{eq:pdef})).
\end{lemma}

\begin{proof}
Fix $\F_t$-measurable versions of $\rho_t(Y_\sigma)$ and $\rho_t(Y_\varpi)$, put $A\defined[\rho_t(Y_\sigma)\leq\rho_t(Y_\varpi)]\in\F_t$, and let $\varsigma(\omega)\defined\sigma(\omega)$ for $\omega\in A$ and $\varsigma(\omega)\defined\varpi(\omega)$ for $\omega\in A^c$. Then $\bar\varsigma_{t-1}=\bar\pi_{t-1}$, as $\bar\sigma_{t-1}=\bar\varpi_{t-1}=\bar\pi_{t-1}$; $\varsigma_\tau\triangleleft\F_\tau$ for $\tau\geq t$, as $A\in\F_t\subseteq\F_\tau$; and $g_\tau(\bar\varsigma_\tau,S_\tau)\geq0$, $0\leq\tau\leq T$, as these constraints hold pointwise for both $\sigma$ and $\varpi$. Hence $\varsigma\in P_t(\bar\pi_{t-1})$. As $Y_\pi(\omega)$ depends on $\pi$ only through $\pi(\omega)$, $Y_\varsigma=Y_\sigma$ on $A$ and $Y_\varsigma=Y_\varpi$ on $A^c$. Since $\rho_t=\varrho_t\circ\dots\circ\varrho_T$ is local as a composition of local mappings and $A,A^c\in\F_t$, we get $\rho_t(Y_\varsigma)=\rho_t(Y_\sigma)$ on $A$ and $\rho_t(Y_\varsigma)=\rho_t(Y_\varpi)$ on $A^c$, i.e., $\rho_t(Y_\varsigma)=\rho_t(Y_\sigma)\wedge\rho_t(Y_\varpi)$ a.s.
\end{proof}

\begin{lemma}\label{lem:dds}
Let $\mathcal X\subseteq L^0(\F)$ be nonempty and directed downwards, i.e., for any $X,Y\in\mathcal X$ there exists $Z\in\mathcal X$ with $Z\leq X\wedge Y$ a.s. Then there exist $X_n\in\mathcal X$, $n\in\N$, such that $X_n\downarrow\essinf_{X\in\mathcal X}X$ a.s.
\end{lemma}

\begin{proof}
Apply the corresponding result for the essential supremum of an upward directed family \citep[Appendix~A.5]{FollmerSchied2011} to $-\mathcal X$.
\end{proof}

\begin{lemma}\label{lem:lb}
Let $\mathcal X_i\subseteq L^0(\F)$, $i\in I$, be nonempty. Then
\[
\essinf_{Y\in\bigcup_{i\in I}\mathcal X_i}Y=\essinf_{i\in I}\Bigl(\essinf_{Y\in\mathcal X_i}Y\Bigr)\quad\text{a.s.}
\]
\end{lemma}

\begin{proof}
Put $Z_i\defined\essinf_{Y\in\mathcal X_i}Y$ and $Z\defined\essinf_{i\in I}Z_i$. For each $i\in I$ and $Y\in\mathcal X_i$, $Z\leq Z_i\leq Y$ a.s., so $Z$ is an a.s.\ lower bound of $\bigcup_{i}\mathcal X_i$. If $W$ is another one, then it is an a.s.\ lower bound of each $\mathcal X_i$, so $W\leq Z_i$ a.s.\ for each $i$ and, consequently, $W\leq Z$ a.s. Hence $Z$ is the a.s.\ greatest lower bound of $\bigcup_{i}\mathcal X_i$.
\end{proof}

\begin{lemma}\label{lem:esssup}
Let $\mathcal K\subseteq\F$ be a $\sigma$-algebra, let $W$ be a $[-\infty,\infty]$-valued
random variable, and let $F(u|\mathcal K)$, $u\in\R$, be versions of $\P[W\leq u|\mathcal K]$
that are nondecreasing in $u$ for each $\omega$ (e.g., given by a regular version). 
\begin{enumerate}
\item[(i)] $\esssup(W|\mathcal K)$ is $\mathcal K$-measurable, $W\leq\esssup(W|\mathcal K)$
a.s., and $\esssup(W|\mathcal K)\leq X$ a.s.\ for each $\mathcal K$-measurable
$[-\infty,\infty]$-valued $X$ with $W\leq X$ a.s. In particular, $\esssup(W|\mathcal K)$ does
not depend on the choice of the versions up to a null set.
\item[(ii)] If $\G\subseteq\H\subseteq\F$ are $\sigma$-algebras, then
$\esssup\bigl(\esssup(W|\H)\bigm|\G\bigr)=\esssup(W|\G)$ a.s.
\end{enumerate}
($\esssup$ is defined by (\ref{eq:esssup})).
\end{lemma}

\begin{proof}
(i) Put $S\defined\esssup(W|\mathcal K)$ and let $q\in\mathbb Q$. As $F(\bullet|\mathcal K)\leq1$
is nondecreasing, $[S<q]=\bigcup_{r\in\mathbb Q,\,r<q}[F(r|\mathcal K)=1]\in\mathcal K$, so $S$
is $\mathcal K$-measurable, and $F(q|\mathcal K)=1$ on $[S<q]$. Hence
\[
\P[S<q<W]=\E\bigl(\charf_{[S<q]}\bigl(1-F(q|\mathcal K)\bigr)\bigr)=0,
\]
and $W\leq S$ a.s.\ follows, as $[W>S]=\bigcup_{q\in\mathbb Q}[S<q<W]$. Next, let $X$ be
$\mathcal K$-measurable with $W\leq X$ a.s. Then
$\E\bigl(\charf_{[X\leq q]}(1-F(q|\mathcal K))\bigr)=\P[X\leq q<W]=0$, so
$F(q|\mathcal K)=1$, hence $S\leq q$, a.s.\ on $[X\leq q]$. Outside the union of these
countably many null sets, $S\leq q$ for each rational $q\geq X$, i.e., $S\leq X$.

(ii) By (i), $W\leq\esssup(W|\H)\leq\esssup(\esssup(W|\H)|\G)$ a.s.; the right-hand side being
$\G$-measurable, the minimality in (i) gives $\esssup(W|\G)\leq\esssup(\esssup(W|\H)|\G)$ a.s.
Conversely, as $W\leq\esssup(W|\G)$ a.s.\ and $\esssup(W|\G)$ is $\H$-measurable, (i) gives
first $\esssup(W|\H)\leq\esssup(W|\G)$ and then $\esssup(\esssup(W|\H)|\G)\leq\esssup(W|\G)$
a.s.
\end{proof}

\begin{remark}\label{rem:esssup}
By Lemma~\ref{lem:esssup}~(i), $\esssup(\bullet|\mathcal K)$ coincides a.s.\ with the
conditional essential supremum introduced by \citet{BarronEtAl2003} for bounded random
variables, i.e., the smallest $\mathcal K$-measurable random variable dominating $W$ a.s.;
for $L^0$, see \citet[Theorem~A.1]{LepinetteMolchanov2019}. For real $W$, the identification
also follows from \citet[Lemma~2.6]{CarassusLepinette2022}, by which the conditional essential
supremum is the supremum of the conditional support, since the supremum of the support of a
probability measure $m$ on $\R$ is $\inf\{u:m((-\infty,u])=1\}$. Part~(ii), the tower
property, is noted in \citet[Appendix~A]{LepinetteMolchanov2019}. We include the short proof
because we need $[-\infty,\infty]$-valued $W$ and do not assume complete $\sigma$-algebras.
\end{remark}

\section{\texorpdfstring{$\cvar$, $\VaR$ and Their Mean Versions}{CV@R, V@R and their mean versions} Have No Monotone Local Decompositions}
\label{sec:ce}

\[
\Omega=\{1,2\}\times\{1,2\},\qquad
\P\{(i,j)\}=\tfrac14,\qquad
\F=2^\Omega,\qquad
\F_1=\sigma(\{1\}\times\{1,2\},\{2\}\times\{1,2\}).
\]
Identify a loss $X$ with the matrix $(X_{i,j})_{i,j=1}^2$, let
$x_{(1)}\leq\cdots\leq x_{(4)}$ be its ordered values and put
$\rho(X)=\MCV_{2/3,\lambda}(X)$, $0<\lambda\leq 1$, i.e.,
\[
\rho(X)=\frac{1-\lambda}{4}\sum_{i,j=1}^2X_{i,j}
+\lambda\Bigl(\tfrac34x_{(4)}+\tfrac14x_{(3)}\Bigr)
\]
(for $\lambda=1$, $\rho=\cvar_{2/3}$). With $\beta\defined\frac{3+7\lambda}{1+\lambda}\in(3,5]$,
\[
\rho\!\begin{pmatrix}0&6\\0&0\end{pmatrix}
=\frac32+3\lambda<\frac{3+7\lambda}{2}=
\rho\!\begin{pmatrix}\beta&\beta\\0&0\end{pmatrix},
\qquad
\rho\!\begin{pmatrix}0&6\\\beta&\beta\end{pmatrix}
-\rho\!\begin{pmatrix}\beta&\beta\\\beta&\beta\end{pmatrix}
=\frac{\lambda(1+5\lambda)}{4(1+\lambda)}>0
\]
(for $\lambda=1$, $\beta=5$ and the values are $\frac92<5$ and $\frac{23}{4}>5$).
Suppose that $\rho=\varrho_0\circ\varrho_1$, where
$\varrho_1:\R^{2\times2}\to\R^2$ is local with respect to $\F_1$
and $\varrho_0:\R^2\to\R$ is monotone.
Locality implies that
$\varrho_1(X)=(f_1(x_1),f_2(x_2))$ for some
$f_1,f_2:\R^2\to\R$, where $x_i$ denotes row $i$ of $X$.
The first strict inequality forces $f_1(0,6)<f_1(\beta,\beta)$:
the opposite would contradict monotonicity of
$\varrho_0$. The second strict inequality similarly forces
$f_1(0,6)>f_1(\beta,\beta)$, a contradiction.
Thus this coherent criterion admits no such decomposition, even
without requiring $\varrho_1$ to be monotone.

The same argument applies to the monotone, but not coherent, criterion
$\rho(X)=\MVaR_{2/3,\lambda}(X)$, $0<\lambda\leq1$, i.e.,
\[
\rho(X)=\frac{1-\lambda}{4}\sum_{i,j=1}^2X_{i,j}+\lambda x_{(3)}
\]
(for $\lambda=1$, $\rho=\VaR_{2/3}$):
\[
\rho\!\begin{pmatrix}0&6\\0&0\end{pmatrix}
=\tfrac32(1-\lambda)<\tfrac32(1-\lambda)+3\lambda=
\rho\!\begin{pmatrix}3&3\\0&0\end{pmatrix},
\qquad
\rho\!\begin{pmatrix}0&6\\0&10\end{pmatrix}
=4+2\lambda>4-\lambda=
\rho\!\begin{pmatrix}3&3\\0&10\end{pmatrix}
\]
force $f_1(0,6)<f_1(3,3)$ and $f_1(0,6)>f_1(3,3)$, respectively (for $\lambda=1$, the values are
$0<3$ and $6>3$).

\section{Proof of Lemma~\ref{rem:meas}~(i)}
\label{sec:measproof}

Let $\G=\sigma(A_1,A_2,\dots)$, fix $\omega\in\Omega$ and put $\mu\defined\bigcap_{n\in\N}A_n^\omega$, where $A_n^\omega\defined A_n$ if $\omega\in A_n$ and $A_n^\omega\defined A_n^c$ otherwise. Then $\omega\in\mu\in\G$, so $\mu_\G(\omega)\subseteq\mu$. Conversely, $\mathcal C\defined\{B\subseteq\Omega:\mu\subseteq B\text{ or }B\cap\mu=\emptyset\}$ is a $\sigma$-algebra containing each $A_n$, so $\G\subseteq\mathcal C$, i.e., $\charf_G$ is constant on $\mu$ for each $G\in\G$; hence $\mu\subseteq\mu_\G(\omega)$. Thus $\mu_\G(\omega)=\mu\in\G$.

\end{document}